\documentclass[12pt,a4paper]{article}
\ifdefined\pdfminorversion\pdfminorversion=7\relax\fi
\usepackage[T1]{fontenc}
\usepackage[utf8]{inputenc}
\usepackage[british]{babel}
\usepackage{amsmath,amssymb,amsthm,mathtools,graphicx,geometry}
\usepackage[colorlinks=true,linkcolor=blue,citecolor=blue,urlcolor=blue]{hyperref}
\hypersetup{pdftitle={Backpressure transport in dynamic networks: a stability criterion and exact Ising-phase thresholds},pdfauthor={Elmira Yu. Kalimulina}}
\usepackage{array}
\usepackage{caption,placeins}
\newtheorem{theorem}{Theorem}[section]
\newtheorem{lemma}[theorem]{Lemma}
\newtheorem{proposition}[theorem]{Proposition}
\newtheorem{corollary}[theorem]{Corollary}
\theoremstyle{definition}
\newtheorem{definition}{Definition}[section]
\newcommand{\E}{\mathbb E}
\newcommand{\ind}{\mathbf1}\newcommand{\ZZ}{\mathbb Z}
\title{Backpressure transport in dynamic networks: a stability criterion and exact Ising-phase thresholds}
\author{Elmira Yu. Kalimulina\\
\small Lomonosov Moscow State University, Moscow, Russia\\ \small Corresponding author: \href{mailto:elmira.yu.k@gmail.com}{elmira.yu.k@gmail.com}\\ \small ORCID: \href{https://orcid.org/0000-0001-7158-040X}{0000-0001-7158-040X}}

\date{18 December 2026}

\begin{document}
\maketitle
\begin{abstract}
We study backpressure transport on countable graphs of polynomial growth with uniformly bounded routing corridors. An autonomous random environment determines which sites are open. Even on open routes, particles wait for Poisson service clocks. A comparison flow with uniform mean surplus yields a joint stationary law with uniformly bounded mean occupations if the integrated conditional means of its centred divergences are bounded in $L^1$ uniformly over coordinates and time horizons. Above the variational capacity, finite cuts exclude stationarity. In a stationary ergodic environment some finite weighted sum of occupations then grows at least linearly almost surely. For the square-lattice Ising heat bath, one-spin relaxation verifies the criterion in each pure phase at every finite inverse temperature above criticality.

For small bounded i.i.d. vertex displacements with a density, we obtain exact thresholds almost surely on the resulting Delaunay triangulation for Euclidean routing and hop-count routing with horizontal priority. At equal inputs their low-temperature plus-phase limits are $\mu/3$ and $\mu/2$, respectively, where $\mu$ is the service-clock rate at each site. The normalised difference between the pure-phase thresholds is comparable to the spontaneous magnetisation uniformly in the input ratio. For a nontrivial phase mixture, we separate two errors in predicting the stationary threshold by averaging. As the spin update rate $\kappa$ increases, the phase persists and local configurations sampled at distinct service rings become independent conditional on that phase. For finitely many queue paths on a fixed time interval, starting from deterministic occupations, the total variation error is $O(1/\kappa)$. With both input rates positive, a three-queue event attains this order even from empty queues.
\end{abstract}

\section{Introduction}
A transport network with intermittent links can have a positive mean capacity margin even when its environment relaxes slowly. The occupations record past closures and can remain correlated with the available routes. We prove a sufficient condition for stationary transport over a prescribed invariant environment law on a countable graph. A local comparison flow must have a uniform positive mean surplus, and the time primitive of its centred divergence must be bounded in $L^1$ uniformly over coordinates and horizons. The proof evaluates finite-horizon potentials at potential jump times and uses independence of the arrival and service clocks from the autonomous environment. This leads to a first-moment bound in the joint stationary law. For any prescribed environment law $\nu$, the variational capacity $\lambda_*(\nu)$ bounds the stationary threshold $D_\nu$ from above. The inequality can be strict. Theorem~\ref{lem:exist} and Proposition~\ref{prop:capacity} give the two bounds.

Buche and Kushner~\cite{BK2004} used perturbed Lyapunov functions for scheduling over time-varying channels, and Kushner~\cite{Kushner2006} applied the method to multihop networks. Glynn and Meyn~\cite{GM1996} give bounds on solutions of the Poisson equation from drift conditions. Here a finite-horizon potential enters the occupation balance directly, and its $L^1$ norm is estimated under the prescribed environment law.

In finite networks, backpressure and the description of the capacity region by average feasible service are classical~\cite{TE1992,TE1993,GNT2006}. Bambos and Michailidis~\cite{BM2004,BM2005} study one server with finitely many parallel queues under stationary ergodic modulation and analyse rate stability in feed-forward extensions of their model. Mandjes, Starreveld and Bekker~\cite{MSB2018} studied infinite-server networks with unreliable links. Earlier work on finite unreliable queueing networks studied convergence to stationarity with rerouting governed by node availability~\cite{KalimulinaDCCN2016,KalimulinaDCCN2017}. Sarotte, Soprano-Loto and Baccelli~\cite{SSB2026} use the construction of Loynes to characterise stability away from criticality for finitely many interacting queues with stationary ergodic modulation of arrivals and service.

Neely's finite-network drift analysis uses one-sided bounds on conditional time averages, uniform over histories~\cite[Section~VII-A, Eqs.~(34)--(36), and Theorem~7]{Neely2010}. For random walks in dynamic environments, Redig and Völlering~\cite[Assumption~1a]{RV2013} impose a uniform coupling bound on the environment. On countable graphs, the Jackson-network traffic equations and small-transit results use different service and routing structures~\cite{KKR1988,KPS1996,KS1983,KS1990}; models with interference-dependent rates also admit infinite-volume stability results~\cite{SBF2019,SS2020}. The present criterion concerns uniformly short, state-dependent routes and local divergences measured in a specified invariant environment law.

The square-lattice Ising heat bath tests the criterion in an environment with coexisting phases. Völlering~\cite{Vollering2014} deduced relaxation estimates for general observables from one-spin relaxation in attractive systems. For local observables Theorem~\ref{thm:pure-relaxation} gives a direct argument by positive association and applies the estimate of Lubetzky, Martinelli, Sly and Toninelli~\cite{LMST}. Both phases therefore admit the same capacity criterion, with their own equilibrium clock budgets. Even for a local spin observable, uniform conditional convergence to a chosen phase fails on the full lattice (see Section~\ref{sec:pure-relaxation}).

To compute those budgets exactly, we use a local model with two input streams per source. Routes are confined to four-site cells of the perturbed lattice, and strips share the spin environment but exchange no particles. With Euclidean routing, the second step of a route can use the same clock as both starts in the next row. This adds a third cut to the capacity: arbitrarily long strips constrain the total starts, while two adjacent cells can constrain starts and completions together. Comparison flows give the matching lower bounds for each admissible geometry. Recurrence of the strict finite patterns gives the upper bounds almost surely. The resulting thresholds depend on the ordered patterns in the support of the geometry. The periodic example in Section~\ref{sec:discussion} shows the effect of changing that support.

Perturbed lattice tessellations and traffic on geometric networks have been studied in~\cite{Leipold,LazarShoan,HT2012,Newby2025}; examples of load and congestion in spatial networks include~\cite{Lampo2021,Goto2025,Yan2006}. Rare bottlenecks also constrain currents and stationary densities in exclusion and zero-range systems with site disorder~\cite{BahadoranBodineau,AFGL2000}. Our clock cuts are generated by the routes selected in two adjacent cells or in a strip. Spin ordering explains the direction of the phase comparison once the exact clock budgets have been identified. Corollary~\ref{cor:critical-window} quantifies their separation, using local Ising correlations for the resulting transport observable. Related magnetisation scaling for an electrical conductivity jump appears in the resistor model of Papanikolaou et al.~\cite{Pap2008}.

For a nontrivial mixture of the two phases we compare three quantities. The stationary threshold is the smaller pure-phase threshold. Their mixture-weighted mean is strictly larger. Averaging the available service rates before taking the minimum over cuts can raise the prediction further. In Proposition~\ref{prop:mixture} we compute this last quantity exactly by constructing a single comparison flow that uses the local configuration without observing the phase. At fixed temperature and input ratio, changing only the routing rule can make the second gap appear or disappear (Table~\ref{tab:mixture}). Section~\ref{sec:discussion} compares the fast heat bath with independent draws from the mixture at service rings. Three queue paths distinguish the limiting law from the independent sampling law even with positive transit.

\section{The local routing model}\label{sec:model}
Let $X_z=z+U+Y_z$ for $z\in\ZZ^2$. The displacements $Y_z$ are independent and identically distributed with a density supported in the closed disc of radius $0<\epsilon\le1/10$. An independent shift $U$ is uniform on $[0,2)\times[0,1)$, making the marked point pattern stationary under translations up to relabelling. The geometry is sampled once and held fixed. The particle network uses the Delaunay edges. Spins interact only along the sides of the original square lattice.

\begin{figure}[htbp]\centering
\includegraphics[width=.97\linewidth]{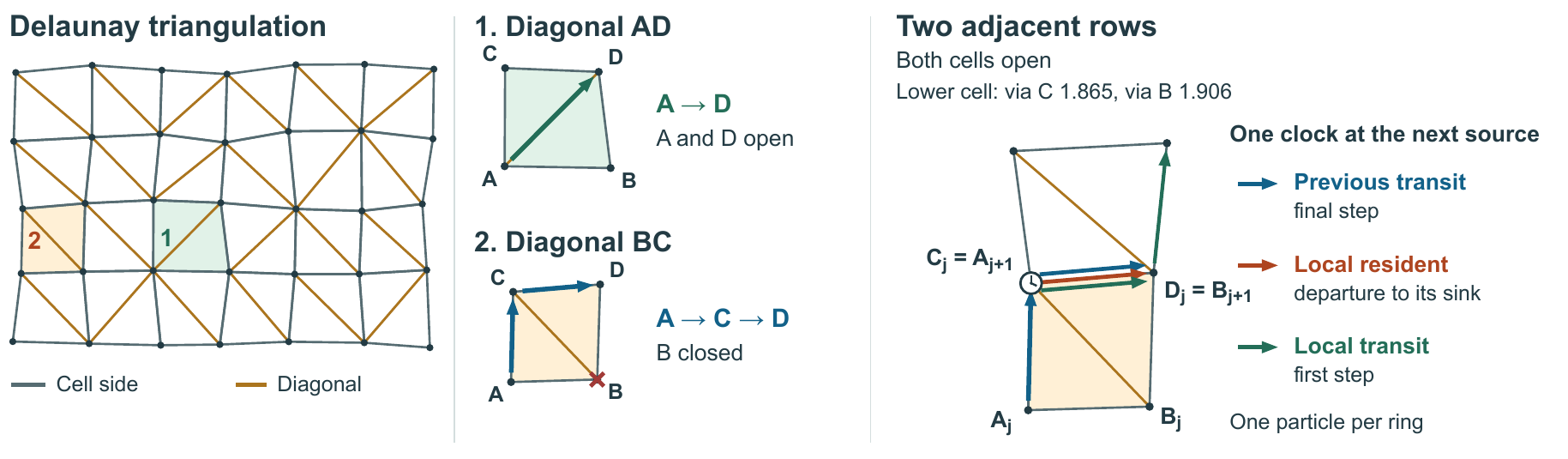}
\caption{Local routes on a triangulation with $\epsilon=0.1$. Cells 1 and 2 in the left panel are enlarged in the centre. A cross marks a closed site. In a cell with diagonal $BC$, a transit particle that takes the branch through $C_j$ uses the clock of $C_j=A_{j+1}$ for its final step. The same clock serves resident departures and transit starts in row $j+1$. Each ring can serve one of the three moves.}\label{fig:geometry}
\end{figure}

For $k,j\in\ZZ$ write $A_j=(2k,j)$, $B_j=(2k+1,j)$, $C_j=A_{j+1}$ and $D_j=B_{j+1}$, suppressing $k$ within one vertical strip and identifying labels with the corresponding displaced sites. A resident type arrives at $A_j$ at rate $\lambda$ and has sink $B_j$. A transit type arrives there at rate $\tau=\vartheta\lambda$, $\vartheta>0$, with sink $D_j$. The resident corridor is the edge $A_jB_j$; the transit corridor is the subgraph induced by the four corners. Particle routes stay in their vertical strip. Distinct strips share the Ising environment. Arrivals are independent Poisson processes. Sites have unlimited capacity and a particle disappears only on reaching its sink. Fig.~\ref{fig:geometry} identifies the site shared by the two rows.

The environment $\xi_z(t)\in\{0,1\}$ indicates whether site $z$ is open. With $\sigma_z=2\xi_z-1$, the environment is the zero-field, isotropic, nearest-neighbour ferromagnetic Ising heat bath with coupling $J>0$. At each site an independent clock of rate $\kappa>0$ resamples the spin from its Gibbs conditional distribution. We work at $\beta_c(2)<\beta J<\infty$, where $\beta_c(2)=\tfrac12\log(1+\sqrt2)$ is the critical inverse temperature at unit coupling. Write $\nu_+,\nu_-$ for its two pure phases. Each is reversible for the heat bath. Indeed, each single-site update is a conditional expectation in the Gibbs law. Restricting updates to a finite box therefore gives a reversible semigroup, and the construction in Appendix~\ref{app:construction} gives the infinite-volume identity by bounded convergence on cylinders. They are invariant under lattice symmetries and are interchanged by spin reversal~\cite{FV}.

A Poisson service clock of rate $\mu>0$ is shared by all types at a site. At each ring and for each type $c$, examine its corridor $H_c$ in the current configuration $e$ of the environment. A type is admissible at $v$ if its sink $d_c$ can be reached along a fully open path, including both endpoints. Write $v'=\varphi_c(v;e)$ for the first step along a shortest such path. We compare Euclidean lengths with hop count. In a hop-count tie between the two branches at $A$, take $B$; in a Euclidean tie use a fixed rule. A closed route retains its particles, and arrivals continue. At $v$ the availability decisions for all its types thus use only the spins in the union of their corridors. For admissible types let $Q_{v,c}$ be the pre-ring occupation number and put $Q_{d_c,c}=0$. Select a type maximising the strictly positive difference $Q_{v,c}-Q_{v',c}$, breaking ties by a fixed ordering. Transfer one particle of this type to $v'$. If no difference is positive, the ring leaves the occupations unchanged. This is backpressure, or MaxWeight with differential backlogs. Given the geometry, all potential arrival, service and environment clocks and their marks are independent; future increments are independent of the initial state.

\begin{definition}
A stationary law over $\nu$ is an invariant probability measure on the product of the occupation space $\mathbb N_0^{\mathcal I}$ and the binary environment space, with environment marginal $\nu$. Here $\mathcal I$ consists of all pairs of types and nonsink sites of their corridors. For a fixed geometry and routing rule the transport threshold under backpressure is
\[
 D_\nu=\sup\{\lambda\ge0:\text{there is a stationary law over }\nu\}.
\]
The definition allows infinite mean occupations. We treat strict inequalities in the load.
\end{definition}

\section{A capacity criterion in a prescribed phase}\label{sec:capacity}
We first give a criterion used for all the geometries in the paper. The underlying graph is countable and connected, with $\sup_o|B_n(o)|\le C(1+n)^{d_G}$ for graph-distance balls. Each type $c$ has a connected corridor $H_c$ with at most $M$ vertices and distinct source and sink $s_c,d_c\in H_c$. Each site lies in the corridors of at most $K$ types. The type-$c$ arrival rate at its source $s_c$ is $\lambda a_c$, with bounded $a_c\ge0$ and at least one $a_c>0$. The service rates satisfy $0<\inf_v\mu_v\le\sup_v\mu_v<\infty$. Arrivals and potential services use independent Poisson clocks. The autonomous binary environment has local marked Poisson updates of bounded range and uniformly bounded total rate per centre. All clocks and marks are independent of one another and of the initial state. Fix an invariant law $\nu$ of this environment and assume that the $\nu$-probabilities of completely open corridors have a common positive lower bound. This holds for the Ising phases by finite energy. At fixed geometry the successor depends only on the spins in the corridor and the fixed routing marks. A type is admissible at $v$ when its sink is reachable from $v$ within the corridor by an open path. Each admissible step goes to an open neighbour and strictly decreases the open-path distance to the sink in the current configuration.

Let $\mathcal I$ be the set of nonsink coordinates $i=(v,c)$. Put $a_i=a_c\ind_{\{v=s_c\}}$, and $F_v$ for the union of corridors containing $v$. An admissible comparison flow is a table of rates $b_{v,c}(e)$, depending only on $e|_{F_v}$, vanishing for inadmissible types and satisfying $b_{v,c}\ge0$ and $\sum_c b_{v,c}\le\mu_v$. Its divergence is
\[
 r^b_{v,c}(e)=b_{v,c}(e)-\sum_{u:\,\varphi_c(u;e)=v} b_{u,c}(e).
\]
Comparison rates depend only on the local environment. Write $P_t$ for the environment semigroup and $\nu f=\int f\,d\nu$.
\begin{theorem}[Stationary transport from an integrated divergence bound]\label{lem:exist}
Suppose a comparison flow satisfies $s=\inf_{i\in\mathcal I}(\nu r_i^b-\lambda a_i)>0$, including the coordinates with no external input. With $g_i=r_i^b-\nu r_i^b$, assume
\begin{equation}\label{eq:relax}
 H_1=\sup_{i\in\mathcal I,\,u\ge0}\left\|\int_0^uP_t g_i\,dt\right\|_{L^1(\nu)}<\infty .
\end{equation}
From empty occupations and initial environment law $\nu$, the time-averaged joint laws are tight. Every weak limit point as the averaging time tends to infinity is stationary over $\nu$ and satisfies $\sup_i\E Q_i<\infty$.
The same initial condition gives $Q_i(t)/t\to0$ almost surely, simultaneously for all $i$.
\end{theorem}
\begin{proof}
Proposition~\ref{prop:construction} gives the process and the continuity of its transition semigroup on bounded cylinder observables.

Choose $a>0$, $w_i=e^{-a d(o,v)}$ and $S_o=\sum_iw_iQ_i$ at each centre $o$. The growth bounds give $J_w=\sup_o\sum_iw_i<\infty$. Denote actual rates by $\sigma_{v,c}(Q,e)$ and their divergences by $r_i^\sigma$. At each $v$, the sum of $w_v\sigma_{v,c}(Q_{v,c}-Q_{v',c})$ dominates its counterpart for $b$ by the maximisation rule; here $w_v=e^{-ad(o,v)}$. Replacing either sum over all sites by its weighted divergence changes it by at most $\bar\mu(M-1)(e^a-1)S_o$, with $\bar\mu=\sup_v\mu_v$. Indeed, an incoming term differs by $(w_v-w_{v'})Q_{v',c}$ per unit rate, its absolute value is at most $(e^a-1)w_{v'}Q_{v',c}$, and each coordinate has at most $M-1$ predecessors.

To obtain the energy balance, start with empty occupations and let $N_i(t)$ count all rings up to $t$ of the arrival clock of type $c$ and the service clocks at every nonsink vertex of $H_c$, for $i=(v,c)$. This Poisson process has rate at most $B_Q=\sup_c\lambda a_c+(M-1)\bar\mu$. Both $Q_i(t)$ and its total variation up to $t$ are bounded by $N_i(t)$. Write $\alpha_i,d_i$ for the predictable rates of its positive and negative jumps, evaluated in the pre-ring state. Then $\alpha_i-d_i=\lambda a_i-r_i^\sigma$ and $\alpha_i+d_i\le B_Q$. A jump of size $\pm1$ changes $Q_i^2/2$ by $\pm Q_i(t-)+1/2$. The compensated counting processes subtract $\int_0^T\alpha_i(t)dt$ and $\int_0^Td_i(t)dt$, respectively. The expected absolute sum of occupation-weighted jump increments is bounded by $\E[(N_i(T)+1)N_i(T)]$. The expected analogous compensator integral is finite by the bounded rates and $Q_i(t)\le N_i(t)$. Compensation therefore gives
\[
 \tfrac12\E Q_i(T)^2
 =\E\int_0^T\!\left[Q_i(t)(\lambda a_i-r_i^\sigma(t))
                       +\tfrac12(\alpha_i(t)+d_i(t))\right]dt .
\]
For fixed $T$, the first and second moments of $N_i(T)$ are uniformly bounded in $i$. The expected sum of the absolute values of the quadratic jump increments is bounded by $\E[(N_i(T)+1)N_i(T)]$ in each coordinate. Multiplication by $w_i$ and summation thus give an absolutely integrable series. With $L_o=\tfrac12\sum_iw_iQ_i^2$ and $s_a=s-2\bar\mu(M-1)(e^a-1)>0$ for small enough $a$, weighted comparison gives
\[
 \E L_o(T)\le \tfrac12 B_QJ_w T-s_a\int_0^T\E S_o(t)dt
       -\sum_i w_i\E\int_0^T Q_i(t)g_i(\xi_t)dt .
\]

Put $G_i^u=\int_0^u P_tg_i\,dt$. Let $t_k$ be the successive rings of $N_i$. Since $Q_i(0)=0$, expanding $Q_i(t)$ as the sum of its jumps writes the cross term as a sum of $\Delta Q_i(t_k)\int_{t_k}^Tg_i(\xi_t)\,dt$ over $t_k\le T$. The sum of their absolute values is bounded by $T\|g_i\|_\infty N_i(T)$, which is integrable. At $S=t_k\wedge T$, the event $t_k\le T$ and the jump on that event are known. Applying~\eqref{eq:stopped-primitive} at $S$ gives
\[
 \E\int_0^T Q_i(t)g_i(\xi_t)dt
   =\E\sum_{k:\,t_k\le T}\Delta Q_i(t_k)G_i^{T-t_k}(\xi_{t_k}).
\]
To bound the last sum, replace $|\Delta Q_i(t_k)|$ by one. The dominating count $N_i$ is independent of the entire environment path. Conditioning on that path and using $\xi_t\sim\nu$ bounds the absolute expectation by $B_Q\int_0^T\|G_i^{T-t}\|_{L^1(\nu)}\,dt\le B_QTH_1$. Thus $T^{-1}\int_0^T\E S_o(t)dt\le B_QJ_w(1/2+H_1)/s_a$. Taking $o=v$ yields uniform first moments for the time averages. For the countable product, choose a cutoff at coordinate $n$ whose tail is at most $2^{-n}\delta$; their product with the compact spin space is a compact set of mass at least $1-\delta$. If $\Pi_T$ denotes the time-averaged law and $\mathcal P_t$ the joint semigroup, then for every bounded cylinder observable $F$,
\[
 |\Pi_T(\mathcal P_t F)-\Pi_T F|\le 2t\|F\|_\infty/T .
\]
Both functions are bounded and continuous by Proposition~\ref{prop:construction}, so every weak limit satisfies the stationarity identity on cylinder functions and hence on the product space. Projection onto the spin coordinates is continuous and all projected laws equal $\nu$. Applying the uniform first-moment bound first to $Q_i\wedge n$ and then taking $n\to\infty$ gives the same bound for the limit.

Retaining the terminal energy in this estimate gives $\mathbb E L_o(t)\le C_+t$, where $C_+=B_QJ_w(1/2+H_1)$ (the subscript will refer to the plus phase in the application). Thus $\mathbb E Q_i(t)^2\le 2C_+t$ by taking the centre at $v_i$. At times $n^2$, Chebyshev's inequality and Borel--Cantelli give $Q_i(n^2)/n^2\to0$ almost surely. Up to $(n+1)^2$ the intervening change is at most $N_i((n+1)^2)-N_i(n^2)=o(n^2)$ almost surely by the Poisson strong law. Intersecting the resulting events over the countable coordinates proves the assertion.
\end{proof}
For nonnegative weights $w=(w_i)$ of finite support put $w_{d_c,c}=0$,
\[
 A(w)=\sum_iw_i a_i,\qquad
 \Phi_w(e)=\sum_v\mu_v\max\bigl(\{0\}\cup
 \{w_{v,c}-w_{\varphi_c(v;e),c}:c\text{ admissible at }v\}\bigr).
\]
Only vertices carrying a positive weight can contribute to $\Phi_w$, a bounded local observable.
\begin{proposition}[Capacity and overload]\label{prop:capacity}
The variational capacity is positive and finite and admits the following two representations:
\begin{equation}\label{eq:dual}
 \lambda_* =\max\{\lambda\ge0:\exists b\text{ admissible},              \nu r_i^b\ge\lambda a_i\ \forall i\}
 =\inf_{w\ge0\text{ of finite support},\ A(w)>0}\frac{\nu\Phi_w}{A(w)} .
\end{equation}
This capacity is an upper bound for the stationary transport threshold. No stationary law on the occupation and environment space with environment marginal $\nu$ exists for $\lambda>\lambda_*$. If the stationary environment is ergodic in time, at any such rate some finitely supported $w$ satisfies, from every initial occupation configuration,
\begin{equation}\label{eq:growth}
 \liminf_{t\to\infty}t^{-1}\sum_iw_i Q_i(t)
 \ge \lambda A(w)-\nu\Phi_w>0\quad\text{almost surely}.
\end{equation}
If every admissible flow with the prescribed uniformly local tables has the relaxation bound~\eqref{eq:relax}, then every $\lambda<\lambda_*$ admits a stationary law over $\nu$ with uniformly bounded first moments.
\end{proposition}
\begin{proof}
On each completely open corridor all successors form a tree rooted at its sink. Give the edge out of a nonsink vertex comparison rate $b_0$ times the number of nonsink vertices in its subtree, with $b_0=\inf_v\mu_v/(KM)$, and zero when that corridor is not completely open. The rate budget holds on every mask and the divergence equals $b_0$ at each nonsink coordinate whenever the corridor is open. Thus the resulting flow $b^{\mathrm{on}}$ satisfies $\inf_i\nu r_i^{\mathrm{on}}=c_{\mathrm{on}}>0$. Since the profile is bounded, small positive loads are feasible. The capacity is bounded by $\mu_{s_c}/a_c$ for any $a_c>0$. The product of the finite-dimensional compact polytopes of local tables is compact; each mean constraint involves only finitely many entries. The primal maximum is attained.

For finite $w$, maximising $\sum_i w_i\nu r_i^b$ separately for each site and local mask gives exactly $\nu\Phi_w$. Conversely, if a rate is infeasible, compactness gives a finite incompatible set of constraints $I_0$. The attainable mean divergences on $I_0$ form a compact convex set $D_0$. Separating the load vector from $D_0-\mathbb R_+^{I_0}$ gives a nonzero nonnegative weight, supported in $I_0$, with $\lambda A(w)>\nu\Phi_w$. Its denominator is positive since $b^{\mathrm{on}}$ gives $\nu\Phi_w\ge c_{\mathrm{on}}\sum_iw_i>0$. This proves~\eqref{eq:dual}.

Under any stationary law, applying balance to $Q_i\wedge n$ and letting $n\to\infty$ yields mean net outflow $\lambda a_i$. The relevant rates are bounded and the jumps of the truncation have absolute value at most one, so no moment of $Q_i$ is needed. Summation against $w$ gives $\lambda A(w)\le\nu\Phi_w$. 
For the pathwise assertion let $m_v(e)$ be the maximum in the definition of $\Phi_w$. At any service ring at $v$ the weighted occupation decreases by at most $m_v(\xi_{t-})$, regardless of the initial queues or the choice of admissible type. Sum these bounds over potential rings up to $t$. Subtracting $\int_0^t\Phi_w(\xi_s)\,ds$ gives a martingale with predictable quadratic variation at most $t\sum_v\mu_v\|m_v\|_\infty^2<\infty$. The martingale strong law, the strong law for arrivals and the ergodic theorem for $\Phi_w$ give~\eqref{eq:growth} on a common event for all initial occupations and all schedules respecting the clocks and routes.

For a rate below $\lambda_*$, take a maximising table $b^*$ and $0<\chi<1-\lambda/\lambda_*$. The comparison flow $(1-\chi)b^*+\chi b^{\mathrm{on}}$ has margin at least $\chi c_{\mathrm{on}}$ in every coordinate, including those with zero external arrivals. Theorem~\ref{lem:exist} applies.
\end{proof}

\subsection{Limits of the general criterion}
\paragraph{Stationary first moments without a uniform primitive bound.}
On the underlying graph $\ZZ$, use disjoint two-site corridors $\{2j,2j+1\}$, one input at each even site, and a common transfer rate $\mu$. Every odd site is always open. The independent gate at $2j$ is reset to Bernoulli$(p)$ at rate $\kappa_j=(1+|j|)^{-1}$, with $0<p<1$. Set $a_j=\kappa_j$. In the rescaled time $s=\kappa_j t$ of pair $j$, its arrivals have rate $\lambda$, the gate rate is one, and the potential service rate is $\mu/\kappa_j$. For $\lambda<\mu p$, a reference queue with gate rate one and potential service rate $\mu$ has a stationary law with finite mean by Theorem~\ref{lem:exist}, since the gate semigroup applied to its centred divergence decays exponentially. Couple an empty queue in each rescaled pair below this reference queue using a shared gate and arrival process and adding service rings to the faster queue. The order is preserved at each update. The resulting uniform mean bound gives a stationary law in each pair by time averaging. Their independent product is stationary and has uniformly bounded means.

Yet any comparison flow in corridor $j$ has the form $c_j\xi_{2j}$ on the support of the environment law. A uniform mean surplus $s>0$ requires $c_jp\ge s$. For the centred divergence the supremum of the $L^1$ norm of the time primitive is $2c_jp(1-p)/\kappa_j$. The ratio of this bound to the mean net outflow $c_jp$ is $2(1-p)/\kappa_j$, so rescaling the comparison flow cannot remove the divergence while keeping a uniform margin. Thus a stationary law with uniformly bounded first moments can exist even when no comparison flow with uniform positive surplus satisfies~\eqref{eq:relax}. This example has such a law at every $\lambda<\lambda_*=\mu p$; the capacity upper bound follows by weighting the single source at $j=0$.

\paragraph{Increased availability can lower capacity.}
Consider a single diamond with branches $ABD$ and $ACD$, an input at $A$, sink $D$, and hop-count priority through $C$. Let $\mu_A=\mu_B=1$ and $\mu_C=1/2$. The environment pins $A,B,D$ open and refreshes $C$ to Bernoulli$(p)$ at rate one, with $0<p<1$. Weight the occupations at $A,C$ by one and that at $B$ by zero. The mean cut budget is $1-p+p/2$: when $C$ is closed the source contributes one, and when it is open only the final step at $C$ contributes $1/2$. This bound is attained in the variational formula by using the source at rate one when $C$ is closed and at rate $1/2$ when it is open, with matching mean completion rates. For $\lambda<1-p/2$, multiply those source rates by $a\in(\lambda/(1-p/2),1)$ and use the full completion rates at $B$ and $C$. The three mean surpluses are $a(1-p/2)-\lambda$, $1-a(1-p)$ and $(1-a)p/2$. Each is positive. This isolates the effect of routing through a smaller downstream clock. In the strip example the analogous restriction arises even with equal clock rates because the final step through $C_j=A_{j+1}$ shares its clock with the next source. The gate functions satisfy~\eqref{eq:relax}. The exact threshold is therefore $1-p/2$, which decreases under the stochastic increase in $p$. In the Ising example below the direction of the ordering follows from the specific increasing observables obtained from its cuts.

\subsection{A sufficient condition for relaxation: Dobrushin contraction}
For a single-site heat bath with common update rate $\kappa$, let $p_x(e)$ be the probability of opening $x$ at an update, and set
\[
 C_{xy}=\sup_{e,e':\,e=e'\;\mathrm{off}\;y}|p_x(e)-p_x(e')|,\qquad
 \delta=\sup_x\sum_y C_{xy}.
\]
Under common clocks and marks, the probability $d_x(t)$ that two copies disagree at $x$ satisfies
$d_x'(t)\le-\kappa d_x(t)+\kappa\sum_y C_{xy}d_y(t)$ almost everywhere. Using variation of constants and the integral form of Gronwall's lemma for $e^{\kappa t}\sup_x d_x(t)$ gives $\sup_x d_x(t)\le e^{-\kappa(1-\delta)t}$ when $\delta<1$. For the general Dobrushin comparison, see~\cite[Theorem~4 and Section~8]{Dob1971}. Coupling an arbitrary mask to an invariant one then gives, for each local $f$,
\[
 \|P_tf-\nu f\|_\infty\le e^{-\kappa(1-\delta)t}\sum_x\operatorname{osc}_x f .
\]
Here $\operatorname{osc}_x f$ is the largest change in $f$ under a change at $x$. The compact Feller environment has an invariant law, and the estimate makes its cylinder marginals independent of the initial law in the limit, establishing uniqueness of the environment marginal. For any admissible comparison flow, $L=\sup_i\sum_x\operatorname{osc}_x r_i^b<\infty$ by locality and bounded rates. Thus $H_1\le L/[\kappa(1-\delta)]$ in~\eqref{eq:relax}, and Proposition~\ref{prop:capacity} gives a joint stationary law with uniformly bounded first moments at every $\lambda<\lambda_*$. Uniqueness here concerns the environment marginal. For the coexisting phases in Theorem~\ref{thm:exact}, the argument below verifies~\eqref{eq:relax} within each phase in place of a Dobrushin bound.

\subsection{Relaxation within a pure Ising phase}\label{sec:pure-relaxation}
For the plus phase, Völlering~\cite[Theorem~3.3 and Corollary~3.4, p.~4]{Vollering2014} bounds the variance of the evolved observable by an integral involving the one-spin variance and a sum of squared gradient norms. For bounded local functions the following direct estimate suffices in both phases.
\begin{theorem}[Pure-phase criterion]\label{thm:pure-relaxation}
For the zero-field square-lattice heat bath at every finite $\beta J>\beta_c(2)$, both stationary pure phases satisfy~\eqref{eq:relax} for any family of local centred observables with uniformly bounded sup norms and support sizes. For each bounded local observable, its stationary time average in either phase equals its phase mean almost surely. In particular, the capacity bounds of Proposition~\ref{prop:capacity} give stationary laws with uniformly bounded first moments below $\lambda_*$ and almost-sure linear growth of a finite weighted count above $\lambda_*$.
\end{theorem}
\begin{proof}
For the square-lattice Ising heat bath put $u=\beta J$. The opening probability given a sum $s$ of the four neighbouring spins is $(1+\tanh(us))/2$. Changing one neighbour has maximal effect $\tfrac12\tanh(2u)$, attained when the other three sum to $1$ or $-1$. The influence row sum is therefore $2\tanh(2u)$, so $\delta<1$ holds for $u<\tfrac14\log 3$. At the critical point the row sum is already $\sqrt2$. The coexistence regime is treated by the following estimates within each stationary phase.

The Ising environment evolves on the square indices regardless of which diagonals carry particles. For a local $f$ write $\operatorname{osc}_x f$ for the maximal change when only site $x$ is changed, and put $h(e)=\sum_x (\operatorname{osc}_x f)e_x$. Both $h\pm f$ are increasing. The conditional opening probability is increasing in every neighbouring spin. Shared heat-bath clocks and uniform marks therefore preserve order, and $P_t(h\pm f)$ are increasing. Positive association of each phase follows from the finite-volume FKG inequality and convergence with homogeneous boundary spins~\cite[Theorems~3.17 and~3.21]{FV}. This association also holds for continuous increasing observables of the whole spin configuration. To see this, fix all spins outside a growing box to the same deterministic configuration. The resulting observables are increasing cylinder functions, and converge uniformly by continuity on the compact spin space. Apply association to $P_t(h+f)$ and $P_t(h-f)$, which are continuous by the graphical construction. Expanding their nonnegative covariance gives $\operatorname{Var}_\nu(P_t f)\le\operatorname{Var}_\nu(P_t h)$. Invariance of $\nu$, translation invariance and the $L^2$ triangle inequality yield
\[
 \|P_tf-\nu f\|_2\le \sqrt{\operatorname{Var}_\nu(P_t h)}
 \le \Big(\sum_x\operatorname{osc}_x f\Big)
        \sqrt{\operatorname{Var}_\nu(P_t\xi_0)} .
\]
At unit update rate, Corollary~4 of Lubetzky, Martinelli, Sly and Toninelli~\cite[p.~345, Eq.~(1.6)]{LMST} applies to the spin at the origin of the infinite square lattice in the plus phase, at every finite $\beta J>\beta_c(2)$. In our time units their bound reads
\[
 \operatorname{Var}_{\nu_+}(P_t\sigma_0)
 \le \exp\!\left[-\exp\!\left(c\sqrt{\log(\kappa t)}\right)\right]
 \qquad\text{for sufficiently large }t
\]
with $c=c(\beta J)>0$. Spin reversal gives the bound in the minus phase, and $\xi_0=(1+\sigma_0)/2$. The preprint of Ganguly and Gheissari~\cite[Cor.~1.2]{GG2026} gives an alternative stretched-exponential bound on the stationary one-spin autocovariance, which equals $\operatorname{Var}_{\nu_+}(P_t\sigma_0)$ at lag $2t$ by reversibility. The square root of the bound is integrable at infinity, since it eventually decreases faster than every power of $t^{-1}$. For comparison, Bodineau and Martinelli~\cite[Theorem~2.1]{BM2002} give lower bounds on the finite-volume relaxation time with plus boundary. Here the criterion uses an upper bound for local observables in the infinite-volume phase. All comparison divergences have uniformly bounded sup norms and support sizes, hence uniformly bounded sums of single-site oscillations. The preceding inequalities now give $\sup_i\int_0^\infty\|P_tg_i\|_{L^2(\nu)}dt<\infty$, which implies~\eqref{eq:relax} by the triangle inequality. For each bounded local $f$ the stationary autocovariance $\nu[(f-\nu f)P_t(f-\nu f)]$ also tends to zero. Integrating this covariance over the time square shows that the stationary time average has variance tending to zero. Its almost sure Birkhoff limit is therefore $\nu f$, as required for the observables in~\eqref{eq:growth}.
\end{proof}

\paragraph{Failure of uniform conditional relaxation.}
For the local service indicator $f=\ind_{AB}$ of two neighbouring open sites, spin reversal gives $\nu_+f-\nu_-f=m_\beta>0$. For either sign and every $T>0$,
\[
 \left\|\frac{1}{T}\int_0^T P_t(f-\nu_\pm f)\,dt\right\|_{L^\infty(\nu_\pm)}
 \ge |\nu_\mp f-\nu_\pm f|=m_\beta .
\]
The time average under the norm is continuous on the compact spin space by the Feller property and bounded convergence. By finite energy, the chosen phase has full support, so its essential supremum norm is the supremum norm. Integrating the average against the other phase gives the bound by invariance. The same reasoning works for averages over a finite set of deterministic observation times. This obstruction concerns two-sided uniform approximation to a fixed phase mean. It does not by itself rule out all one-sided conditional bounds of the kind used in~\cite[Section~VII-A]{Neely2010}. Condition~\eqref{eq:relax} uses the $L^1$ norm in the chosen phase.

\paragraph{Notation used in the capacity and routing calculations.}
$P_t$ acts on environment observables, while $P,L,R,H$ below are four scalar rates. The quantity $H_c$ is a corridor, and $H_1$ is the integrated divergence bound in~\eqref{eq:relax}. We use $D_\nu^{\rm E},D_\nu^{\rm h}$ for thresholds and $D_j$ for the upper-right corner of a cell.

\section{Exact thresholds on the triangulation}\label{sec:tri}
For either pure phase $\nu$, Table~\ref{tab:rates} lists the mean rates used in the threshold formula. Each rate is $\mu$ times the probability of the event in the second column. A string of letters means that all named sites are open, and a bar denotes a closed site. Reflection across the original diagonal $AD$ exchanges $B$ and $C$ and preserves the Ising phase law, so $H=\mu\nu(ACD\bar B)=\mu\nu(ABD\bar C)$. The fully open event has capacity $L-H=\mu\nu(ABCD)$. Both $L-H$ and $H$ are positive by finite energy.

\begin{table}[htbp]\centering
\caption{Local clock rates in a prescribed pure phase}\label{tab:rates}
\begin{tabular}{@{}lll@{}}\hline
Rate & Event & Interpretation\\\hline
$P$ & $AB$ & resident edge (also the rate of a final step)\\
$L$ & $ABD$ & specified branch (same rate for $ACD$)\\
$R$ & $ABD\cup ACD$ & at least one branch is open\\
$H=R-L$ & $ACD\bar B$ & only the branch through $C$ is open\\\hline
\end{tabular}
\end{table}

\begin{theorem}\label{thm:exact}
Apply MaxWeight at each ring of a service clock, with one-edge resident routes and transit between opposite corners within each four-site cell. On a single geometry event of probability one, simultaneously for both pure phases and all $\vartheta>0$, the stationary transport thresholds of Euclidean routing and hop-count routing with horizontal priority are respectively
\begin{align}
 D_\nu^{\rm E}(\vartheta)&=\min\left\{\frac{P}{1+\vartheta},
             \frac{R}{\vartheta},\frac{P+2H}{1+2\vartheta}\right\},\label{eq:Delaunay}\\
 D_\nu^{\rm h}(\vartheta)&=\min\left\{\frac{P}{1+\vartheta},
             \frac{R}{\vartheta}\right\}.\label{eq:horizontal}
\end{align}
All four rates are phase-local expectations. The formulas are independent of the common displacement law and of $\epsilon$ for i.i.d. displacements with a density supported in the disc of radius $0<\epsilon\le1/10$. The lower bounds hold on each admissible triangulation. The matching upper bounds apply to every scheduling discipline using the specified routes and clocks.
\end{theorem}

\begin{proposition}[Strict-load regimes]\label{prop:strict-load}
For either threshold in Theorem~\ref{thm:exact}, backpressure has a stationary law with uniformly bounded first moments over the specified phase at every smaller input. At a larger input no stationary law over that phase exists. For each geometry in the full-measure event and each overload, there are disjoint finite windows of positive spatial density. From any initial occupation state with the stationary environment, a finite weighted count in each window grows at least linearly, almost surely.
\end{proposition}
The two lower bounds are proved by the comparison flows below and Theorem~\ref{thm:pure-relaxation}. Section~\ref{sec:patches} proves the matching cuts and the positive-density overload statement by Proposition~\ref{prop:capacity}. The separation of the phase thresholds is quantified in Corollary~\ref{cor:critical-window}.

\paragraph{Resident input above its own clock budget.} In either stationary pure phase put $p_\nu=\nu(A_jB_j)$, the same for every row and strip. At each source, resident departures are bounded by the rings of its service clock while $A_j B_j$ is open. Conditional on the environment this counting process is Poisson, with integrated rate $\mu\int_0^t\ind_{A_j B_j}(\xi_u)\,du$. By the ergodic average above and the Poisson strong law, its rate tends to $\mu p_\nu$ almost surely. Resident arrivals have limiting rate $\lambda$. Thus from locally finite initial occupations,
\[
 \liminf_{t\to\infty}Q_{A_j,r_j}(t)/t\ \ge\ \lambda-\mu p_\nu
 \qquad\text{at every source almost surely,}
\]
where $r_j$ denotes the resident type at that source. Countability gives the simultaneous assertion. Whenever $\lambda>\mu p_\nu$, this identifies a growing occupation at each source, for any choice of diagonals and transit priorities.
\subsection{Capacity of the two uniform priorities on ordinary squares}
Consider side-only squares with a common priority in fully open cells. Three choices of finite weights in~\eqref{eq:dual} identify the local constraints. Write $r_j,t_j$ for the resident and transit types starting at $A_j$. Each listed coordinate has weight one and all other weights are zero. The argument also applies to the indicated rows of a triangulation when their diagonals are $BC$.

Table~\ref{tab:cuts} gives the rate budget seen by each test. A clock contributes its rate once whenever at least one admissible type has a positive weight drop, even when several such types are present.

For parallel queues served by a single clock, the capacity of a set of queues likewise involves the probability that at least one is connected~\cite{TE1993}. In the present strip the second step of one route also uses the service clock at the source in the next row.

\begin{table}[htbp]\centering\small
\caption{Finite tests of the clock budgets in rows with diagonal $BC$. Events in each entry use corner labels local to the named row. The text specifies the unit weights.}\label{tab:cuts}
\begin{tabular}{@{}>{\raggedright\arraybackslash}p{.16\linewidth}>{\raggedright\arraybackslash}p{.36\linewidth}>{\raggedright\arraybackslash}p{.19\linewidth}>{\raggedright\arraybackslash}p{.19\linewidth}@{}}\hline
Support & Clock and event of positive drop & Weighted input & Mean available rate\\\hline
One row $j$ & $A_j$ on $ABD\cup ACD$ & $\tau$ & $R$\\[2pt]
$n$ rows & $A_j$ on $A_jB_j$ for $j<n$ and $A_n$ on $AB\cup ACD$ in row $n$ & $n(\lambda+\tau)$ & $nP+H$\\[2pt]
Two rows,\newline lower prefers $C$ & Lower $A_{j-1}$ on $ABD\bar C$.\newline Upper $A_j$ on $AB\cup ACD$ & $\lambda+2\tau$ & $H+(P+H)$\\\hline
\end{tabular}
\end{table}

\emph{One row.} Give weight one to $(A_j,t_j)$. A positive drop occurs exactly when at least one branch is open. Hence stationarity requires $\tau\le R$.

\emph{A strip of $n$ rows.} Give weight one to $(A_j,r_j)$ and $(A_j,t_j)$ for $1\le j\le n$, and to $(C_j,t_j)$ for $1\le j<n$. In each of the first $n-1$ rows a start through $C_j$ has zero drop. A resident departure, a start through $B_j$ or a preceding transit completion can give a positive drop only on $A_jB_j$, where the resident transfer achieves it. Each of these rows contributes $P$. At $A_n$ either transit branch can give a positive drop, so the contributing event is $AB\cup ACD$ in row $n$, of mean capacity $P+H$. The weight at $(C_n,t_n)$ is zero, so the clock at $C_n$ contributes nothing. This gives $n(\lambda+\tau)\le nP+H$ for any priorities, including for $n=1$. Sending $n\to\infty$ gives $\lambda+\tau\le P$.

\emph{Two adjacent rows.} Suppose that the lower row $j-1$ prefers $C$. Weight $(A_{j-1},t_{j-1}),(C_{j-1},t_{j-1}),(A_j,r_j),(A_j,t_j)$. At the lower source only a start through $B$ can give a positive drop; it requires $ABD\bar C$ and has mean capacity $H$. At the upper source $A_j=C_{j-1}$, three types share a clock. At least one positive drop exists exactly on $AB\cup ACD$ in that cell, with mean capacity $P+H$, regardless of its priority. Hence $\nu\Phi_w=P+2H$ and stationarity requires $\lambda+2\tau\le P+2H$.

Conversely, under horizontal priority and the two strict inequalities choose $\tau<\widehat\tau<\min(P-\lambda,R)$. Split $\widehat\tau=x+y$ with $0<x<L$, $0<y<H$, possible since $\widehat\tau<R=L+H$. Allocate mean $x$ to starts via $B$ on $ABD$ and $y$ to starts via $C$ on $ACD$ with $B$ closed. Each allocation is a constant fraction of the potential rate on its event. After starts, the remaining capacity on $AB$ has mean $P-x>\lambda+y$. Split it in constant proportions giving strictly more than $\lambda$ to residents and more than $y$ to final moves from the preceding row. At $B$ the final step $BD$ has rate $\mu\ind_{BD}$ of mean $P>x$. The comparisons are feasible in every mask and their mean divergences have uniform positive margin.

Under vertical priority choose $\widehat\tau>\tau$ preserving $\widehat\tau<R$, $\lambda+\widehat\tau<P$, $\lambda+2\widehat\tau<P+2H$. Send $x=\min(\widehat\tau,H)$ on $ABD$ with $C$ closed. Send $y=\widehat\tau-x$ via $C$, allocating $\min(y,H)$ on $ACD$ with $B$ closed and the remainder on the fully open square. If $x=\widehat\tau$, then $y=0$. Otherwise $x=H$ and $y=\widehat\tau-H<R-H=L$, so the amount $(y-H)_+$ fits on the fully open event of capacity $L-H$. The residual capacity on $AB$ after first steps is $P-x-(y-H)_+$. It exceeds $\lambda+y$ because $\lambda+\widehat\tau+(\widehat\tau-2H)_+<P$. Write $S$ for this residual mean rate and set $s_0=(S-\lambda-y)/3>0$. Allocate mean rates $\lambda+s_0$ and $y+s_0$ to residents and completions from the preceding row by fixed fractions of the residual table; use $\mu\ind_{BD}$ on the right. All divergences have a strict margin, including that at $C$ when $y=0$. Proposition~\ref{prop:capacity} and the pure-phase relaxation bound apply. Thus the uniform horizontal and vertical priorities on side-only squares have thresholds $D_\nu^{\rm h}$ and $D_\nu^{\rm E}$ respectively.
\subsection{Transfer of the flows to the triangulation}\label{sec:transfer}
The disc with a displaced side as diameter has radius at most $1/2+\epsilon$. Its centre shifts by at most $\epsilon$ and its distance from any third point is at least $\sqrt5/2-2\epsilon>1/2+\epsilon$. Thus every side remains a Delaunay edge. Extend the displacements affinely on each of the two standard right triangles of every original square. The derivative on each triangle has column norms at most $2\epsilon$. The resulting displacement field has Lipschitz constant at most $2\sqrt2\epsilon<1$, so adding it to the identity gives a bijection of the plane by the contraction principle. The determinant at each oriented corner of a perturbed cell differs from one by at most $4\epsilon+4\epsilon^2<1$. The cells are convex, without interior sites, and form a tiling. Absolute continuity and countability rule out collinear triples and cocircular quadruples almost surely. The point set is uniformly separated and relatively dense. The Delaunay edges cannot cross its boundary sides, so the triangulation of its interior uses the four corners and has exactly one diagonal. In this convex quadrilateral, $BC$ is the diagonal precisely when the opposite angles at $A$ and $D$ sum to less than $\pi$. Since the four sides are already edges of the triangulation, this local criterion decides the diagonal from the four corners. This is what allows independent trials on vertex-disjoint blocks below.

With diagonal $AD$, the direct step is shortest when its endpoints are open. With $BC$, a shortest open path from $A$ to $D$ goes via $B$ or $C$: a three-edge path needs all four sites and can be shortened by the triangle inequality. At either intermediate site the direct last step to $D$ is shortest. For Euclidean routing, transfer the vertical-priority comparison table just constructed, with its original first-step mean $\widehat\tau>\tau$. Keep the allocation at every left site for every mask. In an $AD$ cell redirect all first steps to $D$. In a $BC$ cell preferring $B$, redirect only the fully open starts from $C$ to $B$. These modifications can only reduce the incoming rate to $C$; its final-step allocation remains available. At $B$ the sole nonsink type has potential capacity $P>\widehat\tau$. Each source retains margin $\widehat\tau-\tau$, and the finitely many possible local allocation patterns give a uniform positive margin. This proves the lower bound by Theorem~\ref{lem:exist}. For unit lengths with $B$ priority transfer the horizontal table instead; only the $AD$ cells require redirection. The same reasoning also gives the vertical lower bound for arbitrary cell-dependent choices of priority in $BC$ cells.

\subsection{Rare patches and spatially localised overload}\label{sec:patches}
We first show that the required configurations have positive probability for every displacement law with a density. Write $\varrho$ for the density and choose a Lebesgue density point $w_*$ of a positive-area level set $\{\varrho\ge c\}$ in the open displacement disc, for some $c>0$. For any fixed finite list of vectors $a_i$ and any fixed $b>0$, all balls $B(w_*+\delta a_i,b\delta)$ have positive probability for sufficiently small $\delta>0$. Indeed, they are contained in $B(w_*,C\delta)$ for a fixed $C$, where the complement of $\{\varrho\ge c\}$ has area $o(\delta^2)$, and each ball has area $\pi b^2\delta^2$. The common translation $w_*$ cancels in every geometric test.

Fix $n\ge1$. After removing that translation, put $x_{ij}=(i+\alpha j+\zeta ij,j)$ for $0\le i,j\le n$, with $0<\alpha\le1/2$ and $\zeta=-\alpha/(4n)$. In the cell based at $(i,j)$ the dot products at $A,D$ are $(1+\zeta j)(\alpha+\zeta i)$ and $(1+\zeta(j+1))(\alpha+\zeta(i+1))$. Both are at least $9\alpha/16$. The two angles are acute and select $BC$. Put $f(v)=\sqrt{1+v^2}$. The path via $B$ minus the path via $C$ has length difference
\[
 -\zeta+f(\alpha+\zeta(i+1))-f(\alpha+\zeta i)\ge \alpha/(8n)
\]
because $|f'|\le1/2$ between the two arguments. Both conditions persist if all the reference displacements are changed within balls of radius $b\alpha$, where $b=1/(1000n)$. The two vectors in each dot product have norms at most two, so its change is bounded by $8b\alpha+4b^2\alpha^2$. The length difference changes by at most $8b\alpha$. The reference displacements have the form $w_*+\alpha a_{ij}$ with fixed $a_{ij}$. Thus for sufficiently small $\alpha$ the balls have positive mass by the density-point argument, and the whole patch occurs with positive probability by independence.

Use translates by an even lattice step at least $n+2$ in both coordinates. These blocks have disjoint vertices and preserve the source columns. The geometry tests depend only on these vertices, so the trials are independent. The patch consequently occurs almost surely, and intersecting over $n$ gives patches of every size. For hop-count routing only the diagonal condition is needed.

If $\lambda$ exceeds the corresponding minimum in Theorem~\ref{thm:exact}, one of the preceding finite weights has $d=\lambda A(w)-\nu\Phi_w>0$. For $\tau>R$ one cell suffices. For $\lambda+2\tau>P+2H$ under Euclidean routing, two adjacent $BC$ cells suffice when the lower one prefers $C$. For $\lambda+\tau>P$, the strip test works for any integer $n>H/(\lambda+\tau-P)$ with diagonal $BC$ in all $n$ cells, including the last. In a finite sample containing this complete strip, stationarity requires $\lambda+\tau\le P+H/n$ when the local spin law is the same as in the selected phase. This is a necessary bound from one strip; other cuts can impose a smaller threshold. The rare patches contain the required cells, with row and column parity preserved. The Ising law is translation invariant on the indices. Thus each translated weight retains the same deficit and rules out stationarity by~\eqref{eq:dual}. Graph balls in the triangulation have at most $(2n+1)^2$ vertices at radius $n$, as each step changes either index coordinate by at most one. The geometry event of finding patches of every size has probability one simultaneously for all input ratios and both phases.

For each fixed load strictly above threshold, take disjoint translates of a sufficiently large patch on a periodic sublattice of spacing $h$ respecting column parity. Their geometry events are independent with common probability $p>0$. The spatial law of large numbers gives density $p/h^2$ of successful translates in expanding index squares, also in physical space by bounded displacements. Intersecting over integer patch sizes and periods makes these geometric conclusions simultaneous. For each successful translate apply~\eqref{eq:growth} to the translated $w$. Conditional on the geometry, countability gives the growth bound simultaneously on all successful translates.

For Euclidean routing the two-row obstruction uses a fixed pair of cells whenever $\lambda+2\tau>P+2H$. On disjoint translates the same geometric event of positive probability suffices throughout this range. Its probability depends on the displacement law, and the two cells within a pair share two corners. In the sharper strip test the residual boundary contribution is $H$. To obtain a positive deficit with this test one needs $n(\lambda+\tau-P)>H$. Thus this test needs longer strips as its deficit per row tends to zero, and the positive density established at each fixed overload gives no uniform lower bound along this approach to the strip boundary.

\paragraph{Finite-window strip bound.}
Let $q$ be the probability of a $BC$ diagonal. Alternate cells have disjoint vertices, so the probability of an $n$-cell $BC$ run is at most $q^{\lceil n/2\rceil}$. Appendix~\ref{app:longest} shows $0<q<1$ and gives the longest run $K_N\sim (2/\gamma)\log N$ almost surely in $N$ columns of strips and $N$ cell rows, for the exponential run rate $\gamma$. For complete corridors with the selected phase marginals, the strip contributes the necessary bound $\lambda(1+\vartheta)\le P+H/K_N$. Its correction is $(\gamma H/2+o(1))/\log N$ almost surely. This estimates one specified cut. With finite-volume spins, the cut must instead use the clock budgets under the box Gibbs law, as explained in Appendix~\ref{app:diagnostics}.

\subsection{Comparison of phases and cost of routing}
Let $n_{\mathrm{o}}$ count the open corners of one cell and $k(e)$ count the sides whose endpoints are both open. Square symmetries give $P/\mu=\nu(k)/4$ and $H/\mu=\nu(n_{\mathrm{o}}=3)/4$. Hence
\[
        (P+2H)/\mu=\nu(g),\qquad
        g(e)=k(e)/4+\tfrac12\ind_{\{n_{\mathrm{o}}=3\}} .
\]
The function $g$ is zero for $n_{\mathrm{o}}\le1$, equals zero or $1/4$ for $n_{\mathrm{o}}=2$, and equals one for $n_{\mathrm{o}}=3,4$. Thus all three numerators for vertical priority are proportional to expectations of nonconstant increasing functions; for $P,R$ the functions are the indicators of $AB$ and $AD(B\cup C)$. Write these three functions as $f_1=\ind_{AB}$, $f_2=\ind_{AD(B\cup C)}$ and $f_3=g$. This identifies the monotone local observables behind the phase comparison. The following estimates give their effect on the minimum across the cuts.

\begin{corollary}[Width of the transport window]\label{cor:critical-window}
Under the assumptions of Theorem~\ref{thm:exact}, write $u=\beta J$, $u_c=\beta_c(2)$ and $m_\beta=\nu_+\sigma_0$. For $u_c<u<\infty$, $\vartheta>0$ and $r\in\{\mathrm E,\mathrm h\}$,
\begin{equation}\label{eq:critical}
 \tfrac12 m_\beta \le \frac{1+\vartheta}{\mu}
       \bigl(D^r_{\nu_+}(\vartheta)-D^r_{\nu_-}(\vartheta)\bigr)
       \le 2m_\beta .
\end{equation}
Consequently the normalised width is of order $(u-u_c)^{1/8}$ as $u\downarrow u_c$, uniformly in the input ratio. Since $0<D^r_{\nu_-}\le\mu/(1+\vartheta)$, this also gives $D^r_{\nu_+}\ge(1+m_\beta/2)D^r_{\nu_-}$.
\end{corollary}
\begin{proof}
Let $\Delta f=\nu_+f-\nu_-f$ and $m=m_\beta$. Spin reversal gives $\Delta f_1=m$. Square symmetry gives $\nu f_2=\nu(n_{\mathrm{o}}=4)+\nu(n_{\mathrm{o}}=3)/2$, so $\Delta f_2=\nu_+[(n_{\mathrm{o}}-2)/2]=m$. For $f_3$ the difference between a mask and its spin reversal is $\operatorname{sgn}(n_{\mathrm{o}}-2)$, with $\operatorname{sgn}(0)=0$. On four spins this equals three eighths of the sum of the spins minus one eighth of the sum of their four triple products. Hence $\Delta f_3=(3m-t_3)/2$, where $t_3=\nu_+(\sigma_A\sigma_B\sigma_D)$. Baxter evaluated the triplet on a triangular face~\cite{Baxter1975}. Barry et al.~\cite{Barry1991} derived local odd-spin correlations on several planar lattices, including the square lattice. The local three-spin identity of Baxter and Choy~\cite[Eqs.~(5.4), (5.6)]{BC1989}, in the square-lattice limit with two equal couplings $u$ and vanishing third coupling, reads $t_3/m=1-4/(e^{4u}-1)^2$. One can also verify this identity directly. Let $S_1$ and $S_3$ be the sum of the four neighbours of $B$ in spin variables and the sum of their four triple products, respectively. The Ising conditional mean of $\sigma_B$ is $c_1S_1+c_3S_3$, with $c_{1,3}=(\tanh(4u)\mathbin{\pm}2\tanh(2u))/8$, taking $+$ for $c_1$. For $S_1=4$ one has $S_3=4$ and $4(c_1+c_3)=\tanh(4u)$. For $S_1=2$ one has $S_3=-2$ and $2(c_1-c_3)=\tanh(2u)$. The zero case gives zero, and spin reversal covers $S_1<0$. Write $t'$ for the mean product of three of these neighbours. Kaya~\cite{Kaya2020} uses single-site conditioning to study this neighbour triple. The plaquette triple $t_3$ includes the central spin $\sigma_B$. Taking expectations, first directly and then after multiplication by $\sigma_A\sigma_D$, gives
\[
 m=4c_1m+4c_3t',\qquad t_3=2(c_1+c_3)(m+t').
\]
Eliminating $t'$ gives $t_3/m=(2v-1)/v^2$ with $v=\tanh(2u)$, as above. We obtain
\[
   (\Delta f_1,\Delta f_2,\Delta f_3)
        =m\bigl(1,1,1+2/(e^{4u}-1)^2\bigr).
\]
The third factor is between one and two for all $u>u_c$. All three minus-phase expectations are positive by finite energy. All three quotients $(\nu_+ f_i)/(\nu_- f_i)$ consequently exceed one, independently of the input ratio.

Put $z^r_\pm=(1+\vartheta)D^r_{\nu_\pm}/\mu$, $p_\pm=P_\pm/\mu$ and $r_\pm=R_\pm/\mu$, with the subscripts indicating the phase. We have $p_+-p_-=r_+-r_-=m$. Also $\delta_p=p_+-r_+=p_--r_-\ge0$: by the corner count, $\delta_p$ is one quarter of the probability of exactly two adjacent open corners. Set $x=1/\vartheta$. By~\eqref{eq:horizontal},
\[
 z^{\rm h}_\pm=r_\pm+\min\{\delta_p,xr_\pm\}.
\]
The difference $\min(\delta_p,xr_+)-\min(\delta_p,xr_-)$ is nonnegative and is maximal at $x=\delta_p/r_+$, where it equals $\delta_p m/r_+$. By positive association, $r_+\ge\nu_+(ABD)\ge p_+\nu_+(D)>p_+/2$. Consequently $m\le z^{\rm h}_+-z^{\rm h}_-\le (p_+/r_+)m<2m$.

For Euclidean routing, $z^{\rm E}_\pm$ is the minimum of $z^{\rm h}_\pm$ and $c_\vartheta\nu_\pm f_3$ with $c_\vartheta=(1+\vartheta)/(1+2\vartheta)\in(1/2,1)$. Both increments lie between $m/2$ and $2m$. Taking the two minima preserves these bounds, even if different terms minimise in the two phases. This proves~\eqref{eq:critical}. The exponent follows from the identification of the plus-state spin mean with spontaneous magnetisation~\cite[Prop.~3.29 and Rem.~3.30]{FV} and its exact value~\cite{Yang1952,BGJS1973},
\[
 m_\beta=(1-\sinh^{-4}(2u))^{1/8}\sim[8\sqrt{2}(u-u_c)]^{1/8}.
\]
\end{proof}
The width comparison is uniform in $\vartheta$. The relaxation and occupation-moment estimates are proved at fixed $u>u_c$, with a strictly positive flow margin; no uniform bound on $H_1$ or the moments as $u\downarrow u_c$ is asserted. Writing $e_1=\nu_+(\sigma_A\sigma_B)=\nu_-(\sigma_A\sigma_B)$ gives $P_\pm=\mu(1\pm2m_\beta+e_1)/4$ by expanding the indicator of $AB$. In particular, $P_+-P_-=\mu m_\beta$. The two-sided bound above also controls the difference of two minima when different cuts are active in the two phases.

The infimum of the normalised gap divided by $m_\beta$ over both rules and all $u>u_c$, $\vartheta>0$, is $1/2$. At finite $\vartheta$, the gap divided by $m_\beta$ is strictly larger: for horizontal priority the gap is at least $m_\beta$, and both increments in the Euclidean minimum strictly exceed $m_\beta/2$ since $c_\vartheta>1/2$. Indeed, as $u\to\infty$ the four corners are all open in the plus phase and all closed in the minus phase with probabilities tending to one. At fixed $\vartheta$ the Euclidean formula therefore gives $(1+\vartheta)(D^{\rm E}_{\nu_+}-D^{\rm E}_{\nu_-})/(\mu m_\beta)\to(1+\vartheta)/(1+2\vartheta)$, which tends to $1/2$ as $\vartheta\to\infty$. At fixed $u$, for either rule the upper constant can be replaced by $\max\{2/(1+m_\beta),\,1+2/(e^{4u}-1)^2\}$, since FKG gives $r_+\ge p_+(1+m_\beta)/2$ and $c_\vartheta<1$.
Given $AB$ open, the site $D$ has an open neighbour. Its conditional opening probability is at least $(1+e^{4u})^{-1}$ for any exterior spins. Thus $R\ge P/(1+e^{4u})$ in both phases, so $P-R\le e^{4u}R$ and $R/(P-R)\ge e^{-4u}$. For horizontal priority and $0<\vartheta\le e^{-4u}$, the first cut minimises and the window width is exactly $\mu m_\beta/(1+\vartheta)$. In general the minimising cuts in the two phases can differ.

\paragraph{An environment sampled from a phase mixture.}
Ramesan and Baccelli~\cite[Prop.~III.1 in the arXiv version]{RamesanB2021} exhibit a positive probability of infinite workload for a wireless queue with static random interferers. In our model the spins evolve within a phase chosen once. This persistence accounts for the first error below. The second is a Jensen gap. Tang and Jin~\cite[Section~4 and Fig.~6 in the arXiv version]{TangJin2024} distinguish the expected minimum cut from the minimum expected cut in a flow network with switching modes. Here concavity follows directly from~\eqref{eq:dual}. To evaluate the gap we must also show that the averaged cut bounds can be met by local allocations for the prescribed routing rule.

\begin{proposition}[Two distinct effects of phase averaging]\label{prop:mixture}
Fix a geometry in the probability-one event of Theorem~\ref{thm:exact}, a routing rule $r\in\{\mathrm h,\mathrm E\}$ and $\vartheta>0$. Write $D_\pm=D^r_{\nu_\pm}(\vartheta)$ and let $\nu_\alpha=(1-\alpha)\nu_-+\alpha\nu_+$, where $0<\alpha<1$. Evaluate the rates of Table~\ref{tab:rates} under $\nu_\alpha$ and put
\[
 C_1(\alpha)=\frac{P_\alpha}{1+\vartheta},\qquad
 C_2(\alpha)=\frac{R_\alpha}{\vartheta},\qquad
 C_3(\alpha)=\frac{P_\alpha+2H_\alpha}{1+2\vartheta}.
\]
Use $I_{\rm h}=\{1,2\}$ and $I_{\rm E}=\{1,2,3\}$. With the rule understood,
\[
 D_{\nu_\alpha}=D_- < \overline D:=(1-\alpha)D_-+\alpha D_+
 \le \lambda_*(\nu_\alpha)=\min_{k\in I_r} C_k(\alpha).
\]
The second error, $\lambda_*(\nu_\alpha)-\overline D$, vanishes exactly when some index attains the minimum in both phases, allowing ties. For horizontal priority this error is positive precisely for
\[
       r_-/\delta_p<\vartheta<r_+/\delta_p,
       \qquad r_\pm=R_\pm/\mu,\qquad
       \delta_p=(P_\pm-R_\pm)/\mu>0.
\]
\end{proposition}
\begin{proof}
\emph{The phase label.} Let $E_-$ be the event that the spatial mean spin in growing squares converges to $-m_\beta$. By spatial ergodicity~\cite[Lemma~6.66 and Theorem~6.54]{FV}, $\nu_-(E_-)=1$ and $\nu_+(E_-)=0$. Each phase is invariant for the autonomous spin dynamics. Hence for each fixed $t$ the indicators of $E_-$ at times zero and $t$ agree almost surely. For any joint stationary law $\Pi$ over $\nu_\alpha$, any bounded observable $F$ and $Z_t=(Q(t),\xi_t)$,
\[
 \E_\Pi[\ind_{E_-}(\xi_0)F(Z_t)]
 =\E_\Pi[\ind_{E_-}(\xi_t)F(Z_t)]
 =\E_\Pi[\ind_{E_-}(\xi_0)F(Z_0)].
\]
Thus conditioning on $E_-$ and its complement gives stationary laws over the respective phases, without any moment assumption. Conversely, any such pair gives a stationary mixture with these weights. Proposition~\ref{prop:strict-load} therefore gives existence below $D_-$ and excludes it above $D_-$. At $D_-$ existence is equivalent to existence over $\nu_-$ at its own threshold. The first overestimate is $\overline D-D_-=\alpha(D_+-D_-)$, at least $\alpha\mu m_\beta/[2(1+\vartheta)]$ by Corollary~\ref{cor:critical-window}.

\emph{The mixed clock rates.} Use the finite weights of Table~\ref{tab:cuts} in~\eqref{eq:dual}, on cells with diagonal $BC$. A strip of $n$ rows gives $(P_\alpha+H_\alpha/n)/(1+\vartheta)$, a single row gives $C_2(\alpha)$ and two adjacent rows with the lower one preferring $C$ give $C_3(\alpha)$ for Euclidean routing. The same geometry supplies strips of every length. Letting $n\to\infty$ gives the upper bound.

For the reverse bound take $\lambda$ below the displayed minimum and set $\tau=\vartheta\lambda$. Suppress the subscript $\alpha$ on all four rates. The mixture retains square symmetry and finite energy. A single local table uses the observed mask, without access to the phase label. For horizontal priority assign $x=\min\{\tau,L\}$ to starts on $ABD$ and $y=\tau-x$ to starts on $ACD\bar B$. These are mean rates, obtained by taking constant fractions of the clock on each event. We have $y\le H$, and the residual rate on $AB$ has mean $P-x>\lambda+y$.

For Euclidean routing first give $C$ priority on every side-only square. Assign $x=\min\{\tau,H\}$ on $ABD\bar C$. Of the remaining $y=\tau-x$ send $\min\{y,H\}$ on $ACD\bar B$ and $(y-H)_+$ on $ABCD$, both via $C$. The last amount fits since $\tau<R=L+H$ and the fully open rate is $L-H$. The residual mean on $AB$ is
\[
 P-x-(y-H)_+>\lambda+y,
 \qquad\text{since}\quad \lambda+\tau+(\tau-2H)_+<P.
\]
In either case let $S>\lambda+y$ be the residual mean on $AB$. Allocate fractions $\lambda/S$ and $y/S$ of this residual table to residents and completions from the preceding row. Leave the rest unused. At $B$ use the full clock on $BD$, of mean $P>\tau$. As in Section~\ref{sec:transfer}, redirect starts in $AD$ cells directly to $D$ and, for Euclidean routing, redirect fully open starts to $B$ in $BC$ cells preferring $B$. This only decreases the incoming rate at $C$, and the mean input to $B$ is at most $\tau$. Thus all mean constraints in~\eqref{eq:dual} hold. Taking the supremum proves the static formula without a relaxation assumption on the mixture.

\emph{The cost of minimising after averaging.} Each $C_k$ is affine in $\alpha$. Consequently
\[
 \lambda_*(\nu_\alpha)-\overline D
 =\min_{k\in I_r}\big\{(1-\alpha)[C_k(0)-D_-]+\alpha[C_k(1)-D_+]\big\}.
\]
Both bracketed differences are nonnegative, proving the equality criterion. This is the analogue, for a finite minimum, of the common dual optimiser condition for scenario aggregation~\cite[Lemma~2.4]{SongLuedtke2015}. Indeed, minimising over probability vectors on $I_r$ gives the same value as minimising over indices, and a vector is optimal in both phases precisely when its support consists of common minimisers. For horizontal priority, $\delta_p$ is strictly positive by the adjacent-corner identity in the proof of Corollary~\ref{cor:critical-window} and finite energy. With $r_\alpha=R_\alpha/\mu$, the scaled capacity $(1+\vartheta)\lambda_*(\nu_\alpha)/\mu$ equals $r_\alpha+\min\{\delta_p,r_\alpha/\vartheta\}$. Subtracting the linear interpolation of its endpoint values gives
\[
 \frac{1+\vartheta}{\mu}\big(\lambda_*(\nu_\alpha)-\overline D\big)
 =\max\!\left\{0,\min\!\left\{
 \alpha\left(\frac{r_+}{\vartheta}-\delta_p\right),
 (1-\alpha)\left(\delta_p-\frac{r_-}{\vartheta}\right)
 \right\}\right\}.
\]
Since $r_+-r_-=m_\beta>0$, the stated interval is nonempty and the second error vanishes at both endpoints.
\end{proof}

\paragraph{A common minimising sequence on a countable graph.}
Fix the graph, input profile, clocks and routing rule of Section~\ref{sec:capacity}. Let $\nu_0,\nu_1$ be invariant laws of the same environment dynamics. Under the assumptions of that section, put $\nu_\alpha=(1-\alpha)\nu_0+\alpha\nu_1$, $0<\alpha<1$. The variational capacity of this mixture equals the weighted mean of the two capacities if and only if a single sequence of nonnegative, finitely supported weights minimises both ratios in~\eqref{eq:dual} in the limit. Indeed, normalise $A(w)=1$ by homogeneity and write $d_j(w)=\nu_j\Phi_w-\lambda_*(\nu_j)\ge0$. The difference is
\[
 \inf_{w:\,A(w)=1}\big[(1-\alpha)d_0(w)+\alpha d_1(w)\big].
\]
It vanishes exactly when both deviations tend to zero along the same sequence. The criterion concerns variational capacities alone and does not assume attainment of either infimum.

\paragraph{Relaxation and stationarity in the mixture.}
Return to the Ising mixture of Proposition~\ref{prop:mixture}. For a fixed admissible table $b$ write $r_i=r_i^b$, $g_i=r_i-\nu_\alpha r_i$ and $\ell_i=2\alpha(1-\alpha)|\nu_+r_i-\nu_-r_i|$. Then
\[
 \ell_i T\le \left\|\int_0^T P_tg_i\,dt\right\|_{L^1(\nu_\alpha)}
 \le \ell_i T+C .
\]
The lower bound follows by Jensen's inequality in each invariant component. For the upper bound centre $r_i$ at its own phase mean in each component. The two constant offsets contribute $\ell_iT$ in total, and Theorem~\ref{thm:pure-relaxation} bounds the remaining norms uniformly in $i,T$ since the divergences have uniformly bounded supports and sup norms. Thus $H_1<\infty$ holds exactly when all corresponding phase means agree. Above $D_-$, any table feasible for the mixture must violate this equality in some coordinate, since otherwise it would also be feasible over $\nu_-$, where $\lambda_*(\nu_-)=D_-$ by Proposition~\ref{prop:capacity} and Theorem~\ref{thm:pure-relaxation}.

Throughout $D_-<\lambda<D_+$ the plus phase is the only Ising Gibbs state admitting stationary transport, by the Aizenman--Higuchi classification~\cite{Aizenman1980,Higuchi1981}, also recovered in~\cite[Corollary~1.1]{CV2012}. In fact, $\nu_+$ is the only possible environment marginal of a joint stationary law in this interval. The planar heat bath has bounded, uniformly positive, finite-range rates and satisfies detailed balance with respect to an Ising Gibbs measure. In this setting every invariant spin law is Gibbs~\cite{HS1977,JK2025}.

For $D_-<\lambda<D_+$ start with empty occupations in the stationary mixed environment. On the fixed geometry select, before observing the dynamics, a finite weight $w$ with minus-phase deficit $d=\lambda A(w)-\nu_-\Phi_w>0$ and let $W(t)=w\cdot Q(t)$. By Theorem~\ref{lem:exist} and the overload bound~\eqref{eq:growth}, $W(t)/t\to0$ almost surely in the plus component and $\liminf_{t\to\infty}W(t)/t\ge d$ almost surely in the minus component. Hence the latter event, observed through particle counts alone, has probability $1-\alpha$.

\paragraph{Changing the metric.} In the plus phase FKG gives $L>P/2$ since $\nu_+(D)>1/2$. By symmetry $R/\mu=\nu(n_{\mathrm{o}}=4)+\tfrac12\nu(n_{\mathrm{o}}=3)$ and $P/\mu=R/\mu+\tfrac14\nu(n_{\mathrm{o}}=2,\ \text{the open corners are adjacent})$. Hence $H<P/2$. The third term in the vertical minimum is less than $R/\vartheta$ for all $\vartheta>0$ because $\vartheta(P-2L)<R$. It is less than $P/(1+\vartheta)$ precisely when $\vartheta>2H/(P-2H)$. In this range Euclidean shortest-path routing has a strictly lower threshold on the very same graph than routing by hop count with uniform horizontal tie-breaking. For the other positive transit fractions the plus-phase thresholds coincide. Uniform vertical tie-breaking for hop count gives $D^{\rm E}_\nu$: the vertical comparison flow transfers to every cell, and the same $BC$ patches realise the three upper bounds. At equal input rates, as $\beta J\to\infty$ the Peierls estimate~\cite[ch.~3]{FV} shows that the probability that any of the four corners is closed tends to zero. Thus $P,R\to\mu$ and $H\to0$, so $D^{\rm E}_{\nu_+}(1)\to\mu/3$ and $D^{\rm h}_{\nu_+}(1)\to\mu/2$.

\begin{figure}[htbp]\centering
\includegraphics[width=\linewidth]{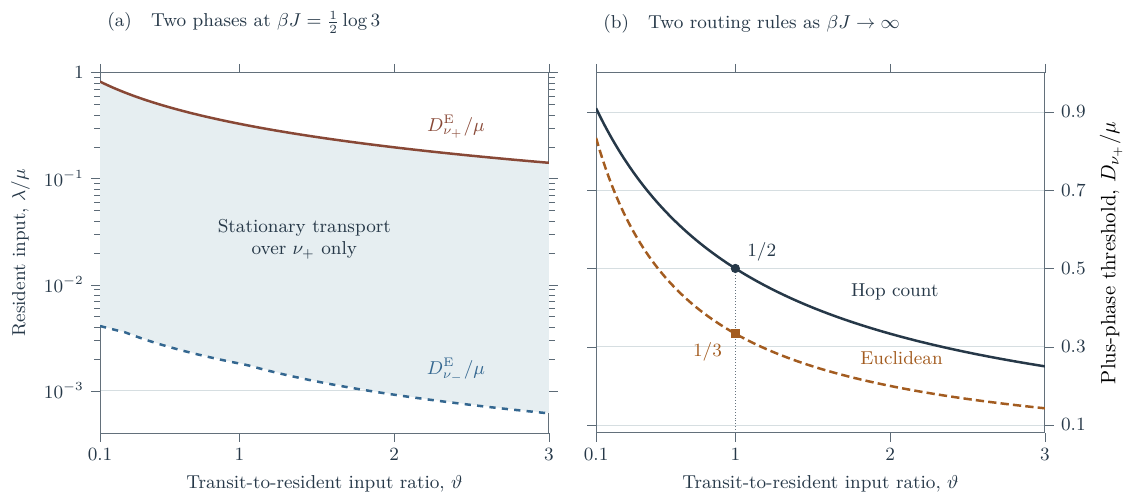}
\caption{Phase and routing thresholds on the same triangulation, in units of the service-clock rate $\mu$. (a) Euclidean routing at $\beta J=\tfrac12\log 3$. The curves connect midpoints of certified threshold intervals. On each interval of $\vartheta$, the shading extends from an upper bound on the minus-phase threshold to a lower bound on the plus-phase threshold. Its interior lies in the phase window. There is stationary transport over the plus phase and at least linear local accumulation in the stationary minus phase. The ordinate is logarithmic. Just above $\vartheta=1$ the minus-phase Euclidean threshold becomes limited by the rate of transit starts. (b) Exact limiting plus-phase curves for Euclidean and horizontal-priority hop-count routing as $\beta J\to\infty$. At equal inputs their values are $1/3$ and $1/2$, respectively.}\label{fig:thresholds}
\end{figure}

Fig.~\ref{fig:thresholds}(a) uses integer transfer-matrix sums for the central cell of a $16\times16$ Ising box with plus boundary. At this temperature each edge has integer weight $3$ for equal spins and $1$ for unequal spins, including bonds to exterior spins. Let $m_{16}$ be the mean spin at any corner of the central cell. Under monotone coupling to the infinite plus phase the probability of a mismatch among the four corners is at most $2(m_{16}-m_\beta)<2.47\times10^{-5}$. Here $m_\beta=(175/256)^{1/8}$, and the bound uses rational interval arithmetic. Spin reversal gives the same estimate for the minus phase. It bounds the error for each $\nu f_i$. The one-sided bounds for the increasing $f_i$ pass through the positive multipliers and the minimum in~\eqref{eq:Delaunay}. At $\vartheta=1$, for instance, $D^{\rm E}_{\nu_+}/\mu$ lies in $[0.329585049,0.329593280]$ and $D^{\rm E}_{\nu_-}/\mu$ in $[0.001802179,0.001810411]$. In the minus phase, $R/\vartheta$ becomes active for horizontal-priority hop-count routing at $R/(P-R)<0.71$. For Euclidean routing it becomes active later, when it meets the two-row cut at $\vartheta_{\rm sw}=R/(P-2L)$, where the certified bounds give $1.02<1823086/1785059\le\vartheta_{\rm sw}\le1847779/1710980<1.08$. For $\vartheta\ge\vartheta_{\rm sw}$ both minus-phase thresholds equal $R/\vartheta$. The accompanying code reproduces the rate enclosures. The interval endpoints were checked with an independent implementation of the integer transfer calculation. Panel (b) follows directly from $P,R\to\mu$ and $H\to0$.

\begin{samepage}
\paragraph{How routing affects the second error.}
At the temperature of Fig.~\ref{fig:thresholds}(a), the certificate gives the following outward-rounded bounds for the three numerators in Proposition~\ref{prop:mixture}, in units of $\mu$.
{\small
\[
\begin{array}{c@{\qquad}cc}
 & \nu_- & \nu_+ \\
 P/\mu & [0.004474316,0.004499009]&[0.958025781,0.958050473]\\
 R/\mu & [0.001823086,0.001847779]&[0.955374551,0.955399243]\\
 (P+2H)/\mu & [0.005406538,0.005431231]&[0.988755147,0.988779839]
\end{array}
\]
}
\end{samepage}
\noindent Divide the rows by $1+\vartheta$, $\vartheta$ and $1+2\vartheta$, respectively. At $\vartheta=1$ in the minus phase,
\[
 \frac{0.005431231}{3}<0.001823086\le \frac{R_-}{\mu}
 \le 0.001847779<\frac{0.004474316}{2}.
\]
Hence $C_3(0)<C_2(0)<C_1(0)$. In the plus phase $C_3(1)<C_1(1)<C_2(1)$. The limiting constraint therefore switches between phases for horizontal priority, whereas the two-row constraint limits both phases for Euclidean routing. At $\vartheta=0.1$ the roles are reversed (Table~\ref{tab:mixture}).

\begin{table}[!htbp]\centering\renewcommand{\arraystretch}{1.12}
\caption{Effect of averaging available service rates at $\beta J=\tfrac12\log 3$. Each pair lists the unique minimising indices of Proposition~\ref{prop:mixture} in the minus and plus phases, in that order. The second error is $\lambda_*(\nu_\alpha)-\overline D$ for any $0<\alpha<1$. The first error is positive in every row.}\label{tab:mixture}
\begin{tabular}{@{}ccccc@{}}\hline
 &\multicolumn{2}{c}{Horizontal priority}&\multicolumn{2}{c}{Euclidean routing}\\
\cline{2-3}\cline{4-5}
$\vartheta$ & Indices & Second error & Indices & Second error\\\hline
$0.01$ & $(1,1)$ & zero     & $(1,1)$ & zero\\
$0.1$  & $(1,1)$ & zero     & $(1,3)$ & positive\\
$1$    & $(2,1)$ & positive & $(3,3)$ & zero\\
$2$    & $(2,1)$ & positive & $(2,3)$ & positive\\\hline
\end{tabular}
\end{table}

\FloatBarrier
\paragraph{Particle readout and finite boxes.}
The argument following Proposition~\ref{prop:mixture} separates the phases through the single scalar $W(t)/t$ from empty occupations. The variance bounds and the order of limits for its finite-box implementation are given in Appendix~\ref{app:diagnostics}. They concern a finite-time observation under a prescribed spin boundary.

\section{A tolerance in the comparison of two open routes}\label{sec:tolerance}
For a $BC$ cell put $\Delta=|AB|+|BD|-|AC|-|CD|$. In the fully open cell choose $C$ precisely when $\Delta>\eta$, for a fixed tolerance $\eta\ge0$. With just one open branch use it, and keep the direct rule on $AD$ cells. For every $\eta\ge0$ the rule selects a shortest path in hop count, with a geometric rule for ties. Let $M(\epsilon)$ be the maximum of $\Delta$ over four displacements in the closed disc.
\begin{corollary}\label{cor:tolerance}
If the displacement law has support equal to the whole closed disc, almost surely, simultaneously for both phases, all $\vartheta>0$ and all $\eta\ge0$, the stationary transport threshold equals $D_\nu^{\rm E}(\vartheta)$ for $0\le\eta<M(\epsilon)$ and $D_\nu^{\rm h}(\vartheta)$ for $\eta\ge M(\epsilon)$. When these values differ, $M(\epsilon)$ is the smallest tolerance restoring the latter threshold.
\end{corollary}
\begin{proof}
Lemma~\ref{lem:tolerance-disk} constructs two adjacent cells with diagonal $BC$ such that $\Delta>\eta$ in the lower cell for each $\eta<M(\epsilon)$. The geometry of the upper cell imposes no requirement on its priority. These conditions are strict in an open product of neighbourhoods and occur with positive probability. Trials on disjoint translates and intersection over rational tolerances below $M(\epsilon)$ yield suitable pairs almost surely for all $\eta<M(\epsilon)$ at once.

The two-row weights of Section~\ref{sec:tri} give $\lambda+2\tau\le P+2H$ on this pair. The one-row and strip weights give $\tau\le R$ and $\lambda+\tau\le P$ on the arbitrarily long $BC$ patches, independently of their priorities. These are the three upper bounds in~\eqref{eq:Delaunay}; the transferred vertical-priority table gives the matching lower bound. For $\eta\ge M(\epsilon)$ the strict test $\Delta>\eta$ fails in every fully open $BC$ cell, so Theorem~\ref{thm:exact} gives the horizontal-priority threshold.
\end{proof}

For a finite set of marked cells, the companion study~\cite{KalimulinaExtremes} examines how linear and quadratic approximations to the Delaunay diagonal test affect the maximum of zero and the observed values of $\Delta$. Selection requires a $BC$ diagonal in the marked cell alone or in both that cell and the cell immediately above it. In either case the path lengths in the marked cell are evaluated exactly.

\section{Discussion}\label{sec:discussion}
\paragraph{Resampling at service times.}
Fix the geometry and routing rule of Proposition~\ref{prop:mixture}. Consider a queue process in which each potential service ring at $v$ draws a fresh local configuration with law $\nu_\alpha|_{F_v}$. A single draw is used for all competing types at the site, independently of the past and the clocks.

The supremum of loads admitting a stationary law for these queues is $\lambda_*(\nu_\alpha)$. Indeed, the draws are independent marks in the construction of Appendix~\ref{app:construction}. Balance of the truncated occupations gives the same finite cut bounds as in Proposition~\ref{prop:capacity}. For any strictly smaller load its proof supplies a comparison table with uniform surplus. Conditional on the pre-ring occupations, average each site's comparison rates over its own mark. Adding the outgoing and subtracting the incoming rates gives $\nu_\alpha r_i^b$. Thus the centred term in the quadratic drift of Theorem~\ref{lem:exist} vanishes after averaging. The same tightness argument gives a stationary law with uniformly bounded first moments.

\paragraph{Accelerating the heat bath.}
Anisimov~\cite{Anisimov2002} establishes weak convergence to queues with averaged rates under fast Markov switching. Gravereaux and Ledoux~\cite{GL2004} obtain a first-order total variation bound for counting processes driven by finite-state Markov chains. Here the phase persists at every speed $\kappa$. We quantify the effect of averaging within that phase on the paths of finitely many queues.

\begin{proposition}[Fast updates on a fixed time interval]\label{prop:fast}
For the strip network with either routing rule, start from deterministic occupations and $\xi(0)\sim\nu_\alpha$. For a finite set $W$ of queues and $0<T<\infty$, let $\mathcal L_\kappa$ denote their joint path law on $[0,T]$. Define $\mathcal L_\infty$ by choosing the phase once with probabilities $1-\alpha,\alpha$ and drawing a fresh independent local configuration from that phase at each potential service ring at $v$, with one draw on $F_v$ shared by all competing types. Then
\[
 d_{\rm TV}(\mathcal L_\kappa,\mathcal L_\infty)\le C_{W,T}/\kappa,
\]
uniformly in the initial occupations at fixed model parameters. For $\lambda,\tau>0$ three queues attain this order even from empty initial occupations.
\end{proposition}
\begin{proof}
Fix the phase $\nu$ and use the unit-speed semigroup $P_s$. For a configuration $z$ on $F_v$ put $f_{v,z}(e)=\ind_{\{e|_{F_v}=z\}}$. The proof of Theorem~\ref{thm:pure-relaxation} bounds each centred semigroup norm by a constant times the same integrable one-spin relaxation bound. Since $|F_v|$ is uniformly bounded,
\[
 h(s)=\tfrac12\sup_v\sum_z
 \|P_sf_{v,z}-\nu f_{v,z}\|_{L^1(\nu)}
 \quad\text{satisfies}\quad \int_0^\infty h(s)\,ds<\infty .
\]

Explore backwards from $W$ at time $T$ using service clocks alone. Retain all previously included queues. At each ring that could change a retained queue for some occupations and mask, include all queues that the update could read for any mask. This uses fixed finite neighbourhoods, independently of the spins. Arrival clocks require no further queues and can be supplied independently after exploration. After $j$ listed rings the total rate of candidate clocks is at most $b(|W|+j)$ for a fixed $b$, since each step adds a bounded number of queues. The number $N$ of listed rings is therefore dominated by the count of births up to $T$ in a linear birth process started from $|W|$, with rate $b$ per individual. In particular $\E N^2<\infty$.

Given the service clocks, write the listed times in forward order as $t_1<\dots<t_N$. Replace the masks by independent draws one at a time, starting at the last ring. The first mask already has the target marginal. For $i\ge2$, given the earlier masks, the probabilities of the possible values at $t_i$ are conditional expectations of $P_{\kappa(t_i-t_{i-1})}f_{v_i,z}$ evaluated at the full spin configuration at $t_{i-1}$, where $v_i$ is the ring centre. That configuration has marginal $\nu$ given the clocks. Conditional Jensen's inequality and the triangle inequality thus bound the total variation distance for the mask vector by
\[
 \sum_{i=2}^N h\bigl(\kappa(t_i-t_{i-1})\bigr).
\]
Using the same arrivals and mapping the masks to the observed paths cannot increase this distance.

To average this sum, return to the backward exploration. Given its history through ring $j$, the waiting time to the next candidate has exponential rate $a_j\le b(|W|+j)$, cut off at the remaining time $u$. The conditional expected cost of the next gap, counted only if the ring occurs, is
\[
 \int_0^u a_je^{-a_js}h(\kappa s)\,ds
 \le b(|W|+j)\|h\|_1/\kappa .
\]
Summing on the events $\{j\le N\}$ gives the bound with constant $b\|h\|_1\E[N(|W|+N)]$. Averaging over the two phases proves the upper bound.

\emph{Sharpness.} Start with one resident at $A_j$ and no other particles. Let $E_T$ be the event that this resident queue and the transit source queues at $A_{j-1},A_j$ stay constant throughout $[0,T]$. This requires no arrivals to the three queues. Under that condition no other particle can compete at $A_j$, so the only further requirement is that its clock never rings while $A_j B_j$ is open. Write $f=\ind_{A_j B_j}$, $P_\pm=\mu\nu_\pm f$ and $P_\alpha=(1-\alpha)P_-+\alpha P_+$. By Poisson thinning and strict convexity,
\[
 \mathcal L_\infty(E_T)=e^{-(\lambda+2\tau)T}
 \big[(1-\alpha)e^{-P_-T}+\alpha e^{-P_+T}\big]
 > e^{-(\lambda+2\tau+P_\alpha)T},
\]
where the right-hand side corresponds to independent draws from the mixture.

Within phase $\nu$, write $Y=\int_0^T f(\xi(t))\,dt$ at speed $\kappa$. Conditional on the spin path, the probability of no potential service of this resident is $e^{-\mu Y}$. On $[0,T]$ the second derivative of this exponential is at least $\mu^2e^{-\mu T}$. Hence
\[
 \E_\nu e^{-\mu Y}-e^{-\mu T\nu f}
 \ge \tfrac12\mu^2 e^{-\mu T}\operatorname{Var}_\nu Y .
\]
For $C_\nu(s)=\operatorname{Cov}_\nu(f,P_s f)$, stationarity gives
\[
 \kappa\operatorname{Var}_\nu Y
 =2\int_0^{\kappa T}(T-s/\kappa)C_\nu(s)\,ds
 \longrightarrow 2T\int_0^\infty C_\nu(s)\,ds>0 .
\]
Indeed, $C_\nu$ is integrable by local relaxation, nonnegative by reversibility and the semigroup property, and continuous at zero with $C_\nu(0)>0$ by finite energy. Multiplying by the no-arrival probability and averaging over the phases gives $\mathcal L_\kappa(E_T)-\mathcal L_\infty(E_T)\ge c/\kappa$ for all large $\kappa$, with $c>0$.

The same order holds from empty queues when $\lambda>0$. Require a single upward jump in the resident queue at time $s\in[0,T/2]$ and no other change in the three paths. The probability element for this arrival and no others in the three streams is $\lambda e^{-(\lambda+2\tau)T}\,ds$. Apply the preceding comparison on $[s,T]$ and integrate over $s$. The variance bound is uniform for $T-s\ge T/2$ by nonnegativity of $C_\nu$.
\end{proof}
The bound depends on $T$ and does not justify interchanging the fast-environment and long-time limits.

\paragraph{Dependence on the geometry.}
The capacity arguments isolate which aspects of the geometry matter. With horizontal priority the strip upper bound requires arbitrarily long $BC$ strips. The additional Euclidean constraint requires a pair of vertically adjacent $BC$ cells whose lower cell prefers $C$. The matching comparison flows work for every admissible diagonal and branch assignment. For stationary markings ergodic under translations that preserve the source columns, each prescribed pattern of positive probability has positive spatial frequency. For a fixed pattern, split its starting sites into finitely many residue classes with spacing greater than its diameter. The spatial ergodic theorem gives each class a frequency. Since their average is positive, one class supplies disjoint copies of positive frequency.

The throughput loss at low temperature has a geometric origin. At equal source rates a vertical first step creates two demands on clocks at left sites in neighbouring rows, even when its length advantage vanishes. The absence of the displacement amplitude from the thresholds reflects two matching bounds. The comparison flows meet the claimed load on every admissible triangulation. For each strictly excessive load a finite arrangement realises a test whose mean input exceeds its entire clock budget. The infinite system contains every prescribed finite pattern constructed in Section~\ref{sec:tri} with positive spatial density. A finite sample can miss the pattern that determines the infinite-system threshold at the chosen load. At zero displacement the four original sites are cocircular, so defining the triangulation requires a choice of diagonal. If all strip cells have diagonal $BC$, the two branches have equal length and the thresholds are those of the chosen priority on ordinary squares. Edge lengths determine route choice. Transfer opportunities occur at rings of the service clock at the departure site, whose rate is independent of edge length.

\paragraph{Exact capacity with $AD$ in every transit cell.}
Shift each odd column down by a fixed $d_0\in(0,1/10)$. The angles at $A,D$ are obtuse in every transit cell, so each of these cells has Delaunay diagonal $AD$. A resident and a transit particle can both move directly to their sinks whenever their respective endpoint pairs are open. For either routing metric and either pure phase, the exact threshold is
\[
 \min\left\{P,\ \frac{\mu\nu(AD)}{\vartheta},                  \frac{\mu\nu(AB\cup AD)}{1+\vartheta}\right\}.
\]
These are the two single-queue constraints and the joint constraint familiar from parallel queues with random connectivity~\cite[Section~III, Eq.~(3.2)]{TE1993}. Here the two connectivity events share the spin at $A$, and the joint budget uses their union probability under the chosen Ising phase. Weights on either source coordinate or both give the three necessary cuts. For sufficiency, write $b_1,b_2,b_{12}$ for the capacities of the disjoint events where only the resident pair is open, only the transit pair is open, or both are open. The three bounds say $\lambda\le b_1+b_{12}$, $\tau\le b_2+b_{12}$ and $\lambda+\tau\le b_1+b_2+b_{12}$. These are equivalent to $(\lambda-b_1)_++(\tau-b_2)_+\le b_{12}$ together with nonnegative loads. Use the exclusive capacities first and share the joint event to meet the remaining demands. This gives an admissible source table with zero divergence on all unused transit coordinates. For a strict subthreshold input, construct the table at a slightly larger input and mix it with the fully open flow of Proposition~\ref{prop:capacity} to obtain a uniform surplus. Theorem~\ref{thm:pure-relaxation} then gives a stationary law. At equal inputs the plus-phase threshold tends to $\mu/2$ as temperature tends to zero. The i.i.d. Euclidean threshold tends to $\mu/3$ at the same inputs. Thus bounded geometric displacements alone allow different thresholds.

The Ising interaction here uses the sides of the original labelled lattice. A Poisson--Delaunay point set or spin interactions along all triangulation edges would require new estimates. The strict-load results leave stationarity at $\lambda=D$ open. One difficulty arises when the limiting obstruction requires increasingly long strips. The present results establish no uniqueness of a joint stationary law over a fixed phase.

\appendix
\section{Geometry of the extremal pair of cells}\label{app:tolerance-disk}
We give the geometric calculation needed in Corollary~\ref{cor:tolerance}. The norm of a side is its Euclidean length.
\begin{lemma}\label{lem:tolerance-disk}
Let $0<r\le1/10$. Set $h=1/\sqrt2$, $x=h-r\cos\theta$ and $u=r(1+\sin\theta)$. Then
\begin{equation}\label{eq:tolerance-disk-maximum}
 M(r)=2\max_{0\le\theta\le\pi/2}
 \left(\sqrt{x^2+(u+h)^2}-\sqrt{x^2+(u-h)^2}\right).
\end{equation}
The maximising cell has strict Delaunay diagonal $BC$ and can be extended upwards by a cell with the same strict diagonal. For $r>0$ we have $M(r)<4\sqrt2\,r$, and $M(r)/r\to4\sqrt2$ as $r\downarrow0$.
\end{lemma}

\begin{proof}
Choose orthonormal axes $(1,1)/\sqrt2$ and $(-1,1)/\sqrt2$ with origin at the centre of the original square. The unperturbed coordinates are $A_0=(-h,0)$, $B_0=(0,-h)$, $C_0=(0,h)$ and $D_0=(h,0)$. Write $z_i$ for the corner displacements, $g_i$ for the gradients of $\Delta$ with respect to them, and $\|z\|=\max_i|z_i|$. Each side has length at least $1-2r$ throughout the product of discs. The derivative of $v\mapsto v/|v|$ has norm $1/|v|$. Each $g_i$ is a signed sum of two unit side vectors; changing the two endpoints changes the side vector by at most $2\|\delta z\|$. Thus $g_i$ has Lipschitz constant at most $4/(1-2r)$. Since $|g_i(0)|=\sqrt2$, it follows that $|g_i(z)|\ge b_r=\sqrt2-4r/(1-2r)>0$.

Compactness gives a maximiser. At that point the first-order condition on each disc gives $z_i=r g_i(z)/|g_i(z)|$. The right-hand side defines a self-map of the product of discs with Lipschitz constant at most
\[
 \frac{4r}{(1-2r)b_r}\le\frac{1/2}{\sqrt2-1/2}<1.
\]
This bound follows by integrating the derivative along the segment between two configurations. Uniqueness of the fixed point gives uniqueness of the maximiser. Reflection in $x=0$ together with interchanging $A,D$ preserves $\Delta$ and its domain. Hence $A,D$ are mirror images and $B,C$ lie on the axis. Both of their vertical derivatives are negative, so $B=(0,-h-r)$ and $C=(0,h-r)$.

The contribution from $A$ is $f(A)=|A-B|-|A-C|$. The ordinate of $A$ lies between those of $B,C$, so $f_y>0$. At the fixed point the displacement of $A$ has positive vertical component. Thus $A$ lies above the midpoint of $BC$ and to the left of the axis, yielding $f_x=A_x\bigl(|A-B|^{-1}-|A-C|^{-1}\bigr)>0$. Consequently $A=(-h+r\cos\theta,r\sin\theta)$ with $0<\theta<\pi/2$. Equal contributions from $A,D$ give \eqref{eq:tolerance-disk-maximum}. For example, substituting $r=0.1$ and maximising numerically gives $M(0.1)\approx0.562843$.

To identify the diagonal at the maximiser, put $t=r/h$ and choose $\theta_0\in(0,\pi/2)$ with cosine $2t/(1+t^2)$ and sine $(1-t^2)/(1+t^2)$. At $\theta_0$ the vector from the midpoint of $BC$ to $A$ is $(-x,u)=h(-\sin\theta_0,\cos\theta_0)$, and $A'(\theta_0)$ points radially outwards. For $|b|=h$, $|e|=1$ and $he\ne b$ we have $\frac{d}{ds}|se-b|\big|_{s=h}=|he-b|/(2h)$. Apply this identity at both endpoints of $BC$ relative to its midpoint to obtain radial derivative $f/(2h)>0$. The derivative of $f(A(\theta))$ is therefore positive at $\theta_0$ and negative at $\pi/2$, where $A'=(-r,0)$. A stationary point lies between them. There both components of the gradient of $f$ are positive, so the displacement of $A$ points along its gradient. This holds for $D$ by reflection and for $B,C$ by symmetry about the vertical axis. We have recovered the unique fixed point. At the maximiser $\theta>\theta_0$, and
\[
 x^2+u^2-h^2=2r\,[r(1+\sin\theta)-h\cos\theta]>0 .
\]
The points $A$ and $D$ lie outside the circle with diameter $BC$, so both opposite angles at $A,D$ are acute. The strict Delaunay diagonal is $BC$.

In the original axes the vertical component of $C\to D$ is $r(1+\sin\theta-\cos\theta)/\sqrt2>0$. Give the two new vertices in the next row the same displacements as $C,D$, respectively. The upper cell is a parallelogram with vertical side $(0,1)$ and acute angles at its lower left and upper right corners. For each $\eta<M(r)$ both strict diagonals and the lower-cell inequality $\Delta>\eta$ persist after slightly shrinking all six displacements and on open neighbourhoods of the resulting interior points. Full support in the disc gives this two-cell pattern positive probability.

To estimate the constant, denote the unit directions of $AB,BD$ by $p,q$, and rotation through $\pi/2$ by $J_0$. Bound the lengths of $AC,CD$ below by their projections onto $w=J_0p$ and $v=-J_0q$ respectively. The resulting linear upper bound for $\Delta$ vanishes on the original square. Its coefficients at the displacements of $A,B,C,D$ are $w-p,p-q,v-w,q-v$. By the parallelogram law the sum of their norms is $2\sqrt2+|p-q|+|p+q|\le4\sqrt2$. Equality in the resulting bound $\Delta\le4\sqrt2\,r$ would require $p\perp q$ and equality in both projection bounds. The cell would then be a rectangle with $\Delta=0$. At $\theta=\pi/2$ the formula \eqref{eq:tolerance-disk-maximum} gives the lower bound
\[
 2\left(\sqrt{1+2\sqrt2\,r+4r^2}
 -\sqrt{1-2\sqrt2\,r+4r^2}\right)=4\sqrt2\,r+O(r^3),
\]
which proves the asserted limit.
\end{proof}

\section{Graphical construction and restart at stopping times}\label{app:construction}
Fix the geometry and the routing marks of Section~\ref{sec:capacity}. Give $\mathsf X=\mathbb N_0^{\mathcal I}\times\{0,1\}^V$ the product topology of discrete factors. Superpose the potential arrival, service and environment clocks at each site, retaining the event type and update marks. These marked Poisson processes are independent across sites with rates bounded by a common $h$: at most $K$ types have a source at any one site. Every update at $v$ reads or changes only sites in $B_R(v)$, where $R$ is the maximum of one, the environment update range and $M-1$. Indeed, every type considered by the transfer rule at $v$ has a connected corridor of size at most $M$ containing $v$.

\begin{proposition}\label{prop:construction}
For every initial state the clocks determine a unique evolution. Each coordinate has right-continuous paths with left limits and only finitely many jumps on each bounded interval. Its semigroup sends bounded cylinder functions to bounded continuous functions. At every almost surely finite stopping time of the joint clock history, the process restarts from its current state and the autonomous environment restarts from its current mask.
\end{proposition}
\begin{proof}
Fix a finite set $W\subset V$ and $T<\infty$. Trace potential rings backwards from $W$ up to time $T$, including every earlier ring whose update neighbourhood intersects that of a ring already traced. In a chronological chain of $n$ rings ending at $W$, the last centre lies within $R$ of $W$ and successive centres are at distance at most $2R$. Put $V_r=\sup_v|B_r(v)|<\infty$. There are at most $|W|V_R V_{2R}^{n-1}$ lists of centres. For each list the expected number of ordered tuples of distinct rings is at most $(hT)^n/n!$ by independence across sites, the Poisson factorial moment formula at repeated sites, and the volume of the time simplex. The sum over $n\ge1$ is finite. Almost surely the ancestor rings and their neighbourhoods therefore form a finite dependency set. Simultaneous rings have probability zero by countability.

Chronological updates on that set determine the trajectory in $W$ through $T$. The recursion includes all earlier rings capable of changing any input it uses, so it agrees on overlaps of windows and time intervals. A countable exhaustion constructs the unique measurable path for every initial state on the same event of probability one. Each coordinate has only finitely many possible jumps on bounded intervals and takes its post-ring value at a jump. For $z_n\to z$ and common clocks, initial values eventually agree on the finite dependency set. Hence any bounded cylinder observable of the state at $T$ agrees eventually, and dominated convergence gives continuity of its expectation.

Let $\mathcal F_t$ be the usual augmentation of the history of the initial state and all marked clocks through $t$. For bounded $S$, let $S_m=2^{-m}\lceil 2^m S\rceil\downarrow S$. Conditioning on each possible value of $S_m$ shows that marked increments after $S_m$ have their original joint law independently of $\mathcal F_S\subseteq\mathcal F_{S_m}$. For any finite list of marked counts on $(S_m+a,S_m+b]$, $0\le a<b$, right continuity gives eventual agreement with the corresponding counts after $S$. By a monotone class argument the independence extends to the full future noise. Localisation at $S\wedge n$ gives the same assertion for almost surely finite $S$. Restarting the recursion with this noise proves the claim, since the environment uses only its own clocks and marks.
\end{proof}

For bounded local $g_i$ and $S\le T$, the horizon $T-S$ is $\mathcal F_S$-measurable. Conditional Fubini and the restart property give the identity used in Theorem~\ref{lem:exist},
\begin{equation}\label{eq:stopped-primitive}
 \E\!\left[\left.\int_S^T g_i(\xi_t)\,dt\right|\mathcal F_S\right]
 =\int_0^T\ind_{\{u\le T-S\}} P_u g_i(\xi_S)\,du
 = G_i^{T-S}(\xi_S).
\end{equation}

\section{Finite observations and the longest strip}\label{app:diagnostics}
\paragraph{Distinguishing the phases from a single particle count.}
Fix a rule, a transit ratio and a rate strictly between its two thresholds. For almost every fixed geometry choose one of the finite weights $w\ge0$ witnessing overload in the minus phase, before sampling any spins or clocks. Set $W(t)=\sum_iw_iQ_i(t)$ and $d=\lambda A(w)-\nu_-\Phi_w>0$. Start with empty sites in either stationary pure environment. At time $t>0$ classify the phase as minus if $W(t)\ge dt/2$ and as plus otherwise. Both error probabilities are bounded by $C(w,\lambda)/t$ for fixed parameters.

Indeed, in the plus phase the second-moment estimate above and Cauchy--Schwarz give $\mathbb E_+ W(t)^2\le 2C_+\|w\|_1^2t$. In the minus phase the compensated particle balance gives
\[
 W(t)\ge dt+M_t-\int_0^t g(\xi_s)\,ds,\qquad
 g=\Phi_w-\nu_-\Phi_w .
\]
For the compensated jump martingale, $\mathbb E_- M_t^2\le B_w t$, where $B_w$ is the sum over clocks that can change $W$ of their rates times their largest squared increments. There are finitely many such clocks. Since $g$ is bounded and local, pure-phase relaxation gives $I_w=\int_0^\infty\|P_sg\|_{L^2(\nu_-)}ds<\infty$. Stationarity bounds the variance of the integral in the display by $2t\|g\|_2 I_w$, by integrating the covariance over the time square. Applying Chebyshev's inequality in each phase gives the respective bounds
\[
 \frac{8C_+\|w\|_1^2}{d^2t},\qquad
 \frac{8(B_w+2\|g\|_2 I_w)}{d^2t}.
\]
The types need not be observed separately. Normalise $\|w\|_\infty=1$, and let $V$ be the sites in its support. The total particle count $M_V$ in this finite window dominates $W$. The same test with $M_V(t)$ keeps the minus-phase error bound, and the plus-phase bound holds with $\|w\|_1$ replaced by the number of occupation coordinates at the sites of $V$. Its size and the constants may depend on the distance from threshold.
Mukherjee, Gupte and Mukherjee~\cite{MGM2010} distinguished congested and uncongested communication networks using distributions of delivery times. Here the measured count identifies the phase of the environment at a fixed input rate.
\paragraph{Finite samples prepared with phase boundary conditions.}
Fix the load and the observation sites $V$ as above. Exhaust the labelled lattice by finite boxes $\Lambda_n$, keep complete corridors, start the particles empty and start the spins in the finite-volume Gibbs law $\pi_n^\pm$ with fixed plus or minus exterior. Use the corresponding exterior during the dynamics. Let $e_n^\pm(t)$ be the probability of an incorrect decision from $M_V(t)$, using the same cut and threshold as in infinite volume. Let $B_\ell(V)$ be the radius-$\ell$ neighbourhood in the original lattice. Whenever the finite and infinite local rules agree on this neighbourhood, there are constants $b,v,K>0$, independent of $n,t,\ell$, such that
\[
 e_n^\pm(t)\le \frac{C}{t}
  +\frac12\sum_{x\in B_\ell(V)}
       |\pi_n^\pm(\sigma_x)-\nu_\pm(\sigma_x)|
  +K|V|e^{vt-b\ell}.
\]
Indeed, monotonicity in the Ising boundary condition gives an ordered coupling of the two initial spin configurations in the box. Its disagreement probability at $x$ is half their difference in mean spin in absolute value. With common interior clocks, agreement throughout $B_\ell(V)$ can fail to give agreement of the observation only if a chronological chain reaches $V$ from outside that neighbourhood. Bounded-range updates on this lattice give the last term: the expected number of ordered words of $k$ rings ending in $V$ is at most $K_0|V|(K_1t)^k/k!$, and a chain crossing the buffer has $k\ge\ell/K_2-1$, for fixed positive constants $K_i$. For fixed $t,\ell$, local Gibbs convergence makes the middle term tend to zero. Taking $n\to\infty$, then $\ell\to\infty$, gives $\limsup_{n\to\infty}e_n^\pm(t)\le C/t$. Thus the error tends to zero when the volume limit precedes the long-time limit. This argument concerns a finite-time measurement from empty sites. For each homogeneous fixed boundary the box heat bath is irreducible, so the necessary clock budgets in a stationary finite system use its Gibbs marginal. For example, with a complete $BC$ strip of $\ell$ rows and all original routes and clocks retained on those corridors, the weighted balance is $\ell\lambda(1+\vartheta)\le\mu\sum_{j=1}^\ell\pi(A_jB_j)+\mu\pi(A_\ell C_\ell D_\ell\bar B_\ell)$ under the actual box Gibbs marginal $\pi$. The infinite-volume phase mixture above retains its phase label. The finite-time estimate does not identify a limit of stationary box thresholds.

\subsection{Length of the longest strip}\label{app:longest}
In the first $N$ strip columns ($k=0,\ldots,N-1$) and $N$ rows ($j=0,\ldots,N-1$), let $K_N$ be the longest vertical run of complete $BC$ cells. Write $b_n$ for the joint probability of $n$ consecutive $BC$ cells at a specified start. Adjacent cells share two vertex marks, so independence of vertex displacements does not give $b_n=q^n$. The exponential rate $\gamma=\lim_{n\to\infty}-n^{-1}\log b_n$ exists in $(0,\infty)$ and $K_N/\log N\to2/\gamma$ almost surely. Longest runs in a single $m$-dependent sequence were studied by Novak~\cite{Novak1992}.

Choose two small balls around $w_*$ and $w_*+(0,\delta)$ with radii $\delta/1000$, using the density-point construction in Section~\ref{sec:patches}. Both have positive probabilities $p_L,p_R$. Assign the former ball to every left vertex of the run and the latter to every right vertex. At the centres the vectors forming the angle at $A$ are $(1,\delta),(0,1)$ and those at $D$ are their negatives. Both dot products equal $\delta$. They stay positive throughout these balls by the same perturbation bound as above. Using $-\delta$ gives an $AD$ cell with positive probability, so $0<q<1$. Alternate cells have disjoint vertices, giving $(p_Lp_R)^{n+1}\le b_n\le q^{\lceil n/2\rceil}$. Omitting one intervening cell gives $b_{n+m+1}\le b_n b_m$. With $b_0=1$, Fekete's lemma applied to $\log b_{k-1}$, $k\ge1$, proves existence of $\gamma$. The same bounds give $\tfrac12\log(1/q)\le\gamma\le\log(1/(p_Lp_R))$.

For $k=\lceil(2/\gamma+\chi)\log N\rceil$, the probability of a run of length $k$ is at most $N^2 b_k=N^{-\gamma\chi+o(1)}$. For $k=\lfloor(2/\gamma-\chi)\log N\rfloor$, $0<\chi<2/\gamma$, one can test $N\lfloor N/(k+1)\rfloor$ independent runs, leaving one cell between runs in each column. The factor $2$ in the limit comes from the order $N^2$ of the number of possible starts in the sampled array; one fixed column offers only $O(N)$ starts. The probability that all independent trials fail is at most $\exp\{-N\lfloor N/(k+1)\rfloor b_k\}$. Both bounds are summable along $N=2^j$; monotonicity of $K_N$ and $\log 2^{j+1}/\log 2^j\to1$ extend the almost-sure bound to all $N$. Letting $\chi\downarrow0$ proves the limit. When $K_N\ge1$, the strip cut gives the necessary bound $\lambda(1+\vartheta)\le P+H/K_N$ for complete sampled corridors with the local spin marginals of the chosen phase. The correction to this upper bound is $H/K_N=(\gamma H/2+o(1))/\log N$ almost surely. A matching finite-sample capacity estimate would also have to account for the remaining cuts and the boundary spin law.

The union bound gives $\min\{1,mq^{\lceil n/2\rceil}\}$ as an upper bound on the probability of an $n$-cell $BC$ run at one or more of $m$ prescribed starts. If the displacement law is invariant under reflection of its first coordinate, the vertical reflection of a cell interchanges the diagonals and gives $q=1/2$.

\section*{Acknowledgements}
\paragraph{Use of AI tools.}
The author used OpenAI tools to assist with English translation, language editing and figure preparation. AI tools also assisted with implementing numerical checks and with technical and bibliographic review. The author verified the proofs, references and numerical results and takes full responsibility for the manuscript.

\section*{Funding and competing interests}
This research received no funding. The author declares no competing interests.

\section*{Data and code availability}
The ancillary files provide executable source code, data tables and instructions for reproducing both figures. For Fig.~\ref{fig:geometry} the source generates the vector drawing from a fixed seed and checks the empty-circumdisc condition. For Fig.~\ref{fig:thresholds} the materials include the integer transfer-matrix calculation, an independent check, the certificate for the four-site error bound and the plotting source. The script \texttt{check\_new\_results.py} checks the geometric patch and examples in exact arithmetic. The script \texttt{check\_phase\_mixture.py} verifies Table~\ref{tab:mixture} from the four-site certificate and tests the identities in Proposition~\ref{prop:mixture} on rational inputs.

\end{document}